\documentclass[11pt,a4paper,reqno]{amsart}
\usepackage[T1]{fontenc}
\usepackage{lmodern,microtype,mathtools,amssymb,booktabs,array,graphicx}
\usepackage[hmargin=26mm,vmargin=25mm,headheight=14pt,headsep=6mm]{geometry}
\usepackage[hidelinks,hyperfootnotes=false]{hyperref}
\mathtoolsset{showonlyrefs=true}
\hypersetup{pdftitle={Long-time instability and sharp stabilization of the implicit midpoint method for the two-dimensional Navier-Stokes equations},pdfauthor={Łukasz Płociniczak},pdfsubject={Long-time stability of time discretizations}}

\theoremstyle{plain}
\newtheorem{theorem}{Theorem}[section]
\newtheorem{lemma}[theorem]{Lemma}
\newtheorem{proposition}[theorem]{Proposition}
\newtheorem{corollary}[theorem]{Corollary}
\newtheorem{maintheorem}{Theorem}

\theoremstyle{remark}
\newtheorem{remark}[theorem]{Remark}

\numberwithin{equation}{section}
\newcommand{\norm}[1]{\lVert#1\rVert}
\newcommand{\abs}[1]{\lvert#1\rvert}
\newcommand{\ip}[2]{(#1,#2)}
\newcommand{\rr}{\mathbb R}
\newcommand{\diff}{\,\mathrm d}
\newcommand{\D}{\mathcal D}
\newcommand{\e}{\mathrm e}
\newcommand{\Haz}{H_{\mathrm{az}}}
\DeclareMathOperator{\sgn}{sgn}
\DeclareMathOperator{\artanh}{artanh}
\newcommand{\refdoi}[1]{\href{https://doi.org/#1}{doi:\,#1}}
\title[The implicit midpoint method for the Navier-Stokes equations]
{Long-time instability and sharp stabilization\\
of the implicit midpoint method for the\\
two-dimensional Navier-Stokes equations}
\author{\L{}ukasz P\l{}ociniczak}
\address{Faculty of Pure and Applied Mathematics, Wroc\l{}aw University
of Science and Technology, Wybrze\.ze Wyspia\'nskiego 27,
50-370 Wroc\l{}aw, Poland}
\email{lukasz.plociniczak@pwr.edu.pl}

\begin{document}
\begin{abstract}
We investigate the long-time behavior of the implicit midpoint method applied to the two-dimensional Navier-Stokes equations. We ask: is the gradient of the approximate velocity bounded in $L^2$ for all sufficiently small time steps? We give a negative answer to this question raised by Barrio Sanchez, Trenchea, and Pei in the case when the force is evaluated at the midpoints. Moreover, on the unit disk we construct a single smooth periodic force for which, starting from rest, the velocity stays bounded in $L^2$ whereas the norm of its gradient grows as $n^{1/4}$. On the other hand, the arithmetic means of consecutive velocities are bounded in $H^1$ for arbitrary data and sufficiently small steps. In addition, we prove this estimate uniformly for the weighted means of the one-leg method with $\theta\in[1/2,1]$. 

For the Stokes problem, we find the best asymptotic constant in the growth estimate and the exact uniform bound for a bounded spectrum. Also, we show that for the nonlinear spectral Galerkin method with cutoff $\Lambda$ the condition $\tau\sqrt{\Lambda}\lesssim 1$, with $\tau$ being the time-step, is sufficient on smooth planar domains and necessary on the disk. Finally, taking $\theta=1/2+c\tau$ with any $c>0$ we obtain a long-time bound at the time nodes and second-order convergence for smooth solutions on finite intervals. Moreover, we find that for bounded forces, the order $c^{-1/2}$ of the bound as $c\downarrow0$ is optimal on the disk.
\end{abstract}
\maketitle

\section{Introduction}\label{sec:intro}
We are interested in the long-time behavior of numerical solutions of the two-dimensional incompressible Navier-Stokes equations
\begin{equation}\label{eq:nse}
\left\{
\begin{aligned}
    &u_t-\nu\Delta u+(u\cdot\nabla)u+\nabla p=f, \quad \nabla\cdot u=0, && x\in\Omega,\ t>0,\\
    &u=0, && x\in\partial\Omega,\ t>0,\\
    &u(x,0)=u_0(x), && x\in\Omega,
\end{aligned}
\right.
\end{equation}
where $\Omega\subset\rr^2$ is a bounded domain with a smooth boundary, $\nu>0$ is the kinematic viscosity, and $f\in L^\infty(0,\infty;L^2(\Omega)^2)$ denotes the body force. It is well known that for a solenoidal $u_0\in H^1_0(\Omega)^2$ the solution of \eqref{eq:nse} satisfies \cite{Temam}
\[
    \sup_{t\geq0}\norm{\nabla u(t)}_{L^2(\Omega)}<\infty .
\]
Suppose now that we discretize \eqref{eq:nse} only with respect to time and denote by $u^n$ the approximation to $u(n\tau)$. It is natural to ask whether
\begin{equation}\label{eq:question}
    \sup_{n\geq0}\norm{\nabla u^n}_{L^2(\Omega)}<\infty,
\end{equation}
provided that $\tau$ is sufficiently small. Notice that even an estimate of the error of order two on every finite time interval need not give any information about \eqref{eq:question}, since the error constant may increase with the length of the interval.

For the implicit Euler method the answer to the above question is affirmative \cite{TW06}. Similar results have been obtained for several multistep methods \cite{CW16,GTWWW12,RT23}, implicit-explicit Runge-Kutta schemes \cite{LWWW26} and methods based on scalar auxiliary variables \cite{HSW26}. In the case of fully discrete Crank-Nicolson and linearly extrapolated schemes, the analyzes in \cite{BS19,Tone07} require a relation between the time step and the mesh size. We also mention the error estimates uniform in time proved under exponential stability assumptions in \cite{HR86,HR90}.

Recently, Barrio Sanchez, Trenchea and Pei \cite{BSTP} proved \eqref{eq:question} for the Cauchy one-leg method with a fixed $\theta\in(1/2,1)$. In their conclusions, the authors asked whether their result remains valid for $\theta=1/2$, i.e. for the implicit midpoint method. The limiting values of the parameter are also excluded in the analysis of the related DLN methods \cite{BSPT}. In the present paper, we give a negative answer to the question in \cite{BSTP} for the values $u^n$ at the time nodes, with the force evaluated at the midpoints. In fact, we can take $u_0=0$ and choose a single smooth periodic force, independent of $\tau$.

To see where the difficulty lies, let us first neglect the nonlinear term in \eqref{eq:nse} and consider an eigenfunction $\phi$ of the Stokes operator corresponding to the eigenvalue $\lambda$. If the successive values of the force are $(-1)^n\phi$, then $u^n=a_n\phi$ and
\[
    a_{n+1}=\frac{2-\nu\tau\lambda}{2+\nu\tau\lambda}\,a_n+\frac{2\tau}{2+\nu\tau\lambda}(-1)^n,\quad a_0=0 .
\]
A direct calculation gives
\[
 \lim_{n\to\infty}(-1)^{n-1}a_n=\frac{\tau}{2}.
\]
It is interesting that the right-hand side is independent of $\lambda$. Thus, even though each coefficient is bounded, summation over all eigenfunctions may give an unbounded gradient. The lack of smoothing and the oscillations of Crank-Nicolson approximations have been studied extensively \cite{LR82,Os03,R84}. Discrete maximal $\ell^p$-regularity for $1<p<\infty$ \cite{KLL16} leaves open the estimate \eqref{eq:question}.

To carry the above observation over to the nonlinear problem we consider a flow along concentric circles in the unit disk. The convective term is then a gradient that can be incorporated into the pressure. As we shall see, the particularly simple choice of the spatial part of the force, $g(x,y)=(-y,x)$, allows us to calculate the rate of growth of $\norm{\nabla u^n}_{L^2(\Omega)}$ together with the asymptotic constant. It remains to arrange for the same function of time to produce an alternating component on arbitrarily fine grids. This can be accomplished by the use of lacunary trigonometric series.

Next, by adding two consecutive values of the force, we can eliminate its alternating component. This suggests considering the arithmetic means $(u^n+u^{n+1})/2$, i.e., the quantities calculated in the implicit part of the midpoint method. Moreover, we shall see that the estimate of their gradients can also be made uniform for the weighted means $(1-\theta)u^n+\theta u^{n+1}$ with $1/2\leq\theta\leq1$.

Now, we can ask how can we use this information to bound the gradients at the time nodes? We consider two possibilities. The first is to perturb the midpoint method by taking $\theta=1/2+c\tau$ as in \cite{R88,HR90}. This modification has been used in fluid-structure interaction problems \cite{FW18,RW15} (see also \cite{Aggul,BSTP}). The second is to retain the midpoint method and discretize in space. In both cases, the essential point is to estimate the difference $u^{n+1}-u^n$. It turns out that we need this estimate only at the steps at which the norm of the gradient increases.

The paper is structured as follows. We collect the main results in Section~\ref{sec:main}. Section~\ref{sec:prelim} contains the auxiliary results used in constructing the counterexamples in Section~\ref{sec:endpoints}. In Section~\ref{sec:stages} we consider the midpoint values. The proof for arbitrary data and the two applications of the stage estimate are given in Section~\ref{sec:stab}. We end the paper with numerical illustrations and some further questions.

\section{Main results}\label{sec:main}
By $H$ we denote the solenoidal subspace of $L^2(\Omega)^2$ with a zero normal trace and put $V=H\cap H^1_0(\Omega)^2$. We write $\norm{\cdot}$ for the $L^2$ norm and $\norm v_V=\norm{\nabla v}$. Let $A$ be the Stokes operator with eigenvalues $\lambda_j$, $P$ the Leray projection, and $B$ the projected convection operator. For $t_n=n\tau$ and $\theta\in[1/2,1]$ the Cauchy one-leg method applied to \eqref{eq:nse} takes the form
\begin{equation}\label{eq:scheme}
    \frac{u^{n+1}-u^n}{\tau}+\nu Aw^n+B(w^n,w^n)=f_n,\quad w^n=\theta u^{n+1}+(1-\theta)u^n.
\end{equation}
Here and in what follows, we also use $f$ for the projected force $Pf$. In addition, for continuous data with values in $H$, we put $f_n=f(t_n+\theta\tau)$. In the stability estimates, we may take any sequence $(f_n)\subset H$ satisfying $\sup_n\norm{f_n}\leq F$. Thus, we do not need to prescribe point values of an $L^\infty$ equivalence class. We call $u^n$ the endpoint value and $w^n$ the stage value. For $\theta=1/2$ we obtain the implicit midpoint method. Omitting $B$ gives the corresponding method for the Stokes problem.

\subsection{Instability of the endpoint values}
Let us first consider the Stokes problem with $u^0=0$. The question is: how large can $\norm{u^n}_V$ be if the force is bounded (for example by one)? For fixed $\nu,\tau>0$ denote the corresponding supremum by
\begin{equation}\label{eq:Gn}
    \mathcal G_n=\sup_{\max_{0\leq m<n}\norm{f_m}\leq1}\norm{u^n}_V, \quad B=0,\quad\theta=\tfrac12,\quad u^0=0,\quad n\geq1,
\end{equation}
where $u^n$ solves \eqref{eq:scheme}, and set $\mathcal G_0=0$.

\begin{maintheorem}[Growth for bounded forcing]\label{thm:A}
Let $x_*=1.25643\ldots$ be the positive root of $\e^x=1+2x$ and $\psi_*=(1-\e^{-x_*})/\sqrt{x_*}=0.63817\ldots$.
\begin{enumerate}
\item For the Stokes problem on a bounded smooth domain and for all $\nu,\tau>0$ we have
\[
\frac{\mathcal G_n}{\sqrt{t_n/\nu}}\leq\psi_*\sqrt{1+\frac{(\log 4)^2}{12n^2}}\quad(n\geq2),\quad \lim_{n\to\infty}\frac{\mathcal G_n}{\sqrt{t_n/\nu}}=\psi_* .
\]
\item Let $\Omega$ be the unit disk, $\nu,F>0$ and $0<\tau<4\sqrt2\,\nu/(C_LF)$, with $C_L$ from \eqref{eq:lady}. For each $n$ there is a forcing $f^{(n)}$, smooth on $[0,\infty)\times\overline\Omega$ with $\sup_t\norm{f^{(n)}(t)}=F$, for which the Navier-Stokes midpoint scheme from $u^0=0$ has a unique trajectory $u^m[f^{(n)}]$. These trajectories satisfy
\[
\lim_{n\to\infty}\frac{\norm{u^n[f^{(n)}]}_V}{F\sqrt{t_n/\nu}}=\psi_* .
\]
In particular, for such steps there is no bound on $\sup_n\norm{u^n}_V$ that depends on the forcing only through $F$.
\end{enumerate}
\end{maintheorem}
Now, for each $n$ we can take $f^{(n)}(t)=F\sin(\pi t/\tau)\phi_{j(n)}$, where $\phi_{j(n)}$ is a normalized azimuthal eigenfunction with $\nu\tau\lambda_{j(n)}\sim4n/x_*$. Notice that both the time step and the number of steps are within this construction. Therefore, it is still conceivable that for each fixed $f$ one could find a $\tau_0(f)>0$ for which \eqref{eq:question} is valid whenever $0<\tau\leq\tau_0(f)$. However, the following result rules out this possibility.

\begin{maintheorem}[A single smooth forcing]\label{thm:B}
Let $\Omega$ be the unit disk and $\nu>0$. With $g(x,y)=(-y,x)$ put
\[
f(t)=g\sum_{k=1}^\infty2^{-k^2}\sin(2^k\pi t).
\]
Then $f$ is smooth on $[0,\infty)\times\overline\Omega$, periodic in time with period one and bounded together with all its derivatives. Moreover, for $u^0=0$ and all sufficiently large $k$, the Navier-Stokes midpoint scheme with the step $\tau_k=2^{-k}$ has a unique trajectory, and
\[
\sup_n\norm{u^n}<\infty,\quad\lim_{n\to\infty}n^{-1/4}\norm{u^n}_V=2^{-k^2}\,C_*\,\tau_k^{3/4}\nu^{-1/4}>0,
\]
where $C_*=\sqrt{2\sqrt\pi\,(2-\sqrt2)}=1.441027\ldots$. The limit is taken for each fixed $k$.
\end{maintheorem}
Note that the function $g$ is smooth up to the boundary. However, its tangential component on the unit circle is equal to one, so $g\in H\setminus V$. This distinction is essential in the proof. Note also that the factor $2^{-k^2}$ in Theorem~\ref{thm:B} decreases faster than any power of $\tau_k$ (see Lemma~\ref{lem:means}). Consequently, the increase of the gradient may be difficult to observe on a finite time interval.

It is natural to ask what happens to this example after discretization in space. In the linear case, we can give the best possible bound for the whole class of forces appearing in \eqref{eq:Gn}.
\begin{maintheorem}[Space discretizations]\label{thm:C}
Let $A$ be positive self-adjoint with spectral extrema $\lambda_1=\min\sigma(A)>0$ and $\Lambda=\max\sigma(A)<\infty$, and use $\norm v_V=\norm{A^{1/2}v}$ in \eqref{eq:Gn}. For all $\nu,\tau>0$,
\[
    \mathcal G_\infty:=\sup_{n\geq0}\mathcal G_n
    =\max\left\{\frac{1}{\nu\sqrt{\lambda_1}},\,\frac{\tau\sqrt{\Lambda}}{2}\right\}.
\]
Thus for a family with $\inf_h\lambda_{1,h}>0$, the bound is uniform over $h$ and all sequences satisfying $\sup_m\norm{f_m}\leq1$ if and only if $\sup_h\tau(h)\sqrt{\Lambda_h}<\infty$.
\end{maintheorem}
Notice that, when $\Lambda_h\asymp h^{-2}$ this condition is $\tau\lesssim h$. For the Navier-Stokes equations discretized by the spectral Galerkin method with cutoff $\Lambda$ we obtain, for sufficiently small $\tau$,
\[
    \sup_n\norm{u^n}_V\leq C(1+\tau\sqrt\Lambda)
\]
with $C$ and the step restriction independent of $\Lambda$ (Theorem~\ref{thm:gal-upper}). Moreover, on the disk, Corollary~\ref{cor:galerkin} shows that $\tau\sqrt\Lambda\lesssim1$ is also necessary for a uniform bound over the above class of forces.
\subsection{Stability of the stage values}
\begin{maintheorem}[Stability of the stages]\label{thm:D}
In parts (1) and (2) we take $\theta=1/2$ in \eqref{eq:scheme}.
\begin{enumerate}
\item A sequence $(u^n)_{n\geq0}\subset V$ with stages $w^n\in\D(A)$ solves the Navier-Stokes midpoint scheme if and only if $u^{n+1}=2w^n-u^n$ for all $n\geq0$ and the stages solve the trapezoidal rule driven by the averaged forcing,
\[
\frac{w^n-w^{n-1}}{\tau}+\frac\nu2A\left(w^n+w^{n-1}\right)+\frac12\big[B(w^n,w^n)+B(w^{n-1},w^{n-1})\big]=\frac{f_n+f_{n-1}}{2},\quad n\geq1,
\]
started with the implicit Euler half step $(w^0-u^0)/(\tau/2)+\nu Aw^0+B(w^0,w^0)=f_0$.
\item For the Stokes problem with $u^0=0$ and every forcing sequence $(f_m)\subset H$ we have
\[
\sup_{n\geq0}\norm{w^n}_V\leq\left(C^{(1)}\sqrt{\frac\tau\nu}+\frac{C^{(2)}}{\nu\sqrt{\lambda_1}}\right)\sup_{m\geq0}\norm{f_m},
\]
with absolute constants $C^{(1)}<3.45$ and $C^{(2)}<1.53$. Moreover, for $f_m=0$ and $u^0\in H$ the stages satisfy the smoothing estimate $\norm{w^n}_V\leq(2\e\,\nu t_n)^{-1/2}\norm{u^0}$ for $n\geq1$.
\item For $u^0\in V$ and $\sup_n\norm{f_n}\leq F$ there exist $\tau_0>0$ and $R_0<\infty$ depending only on the data such that for every $0<\tau\leq\tau_0$ and every fixed $\theta\in[1/2,1]$ the Navier-Stokes scheme has a unique trajectory and $\sup_n\norm{w^n}_V\leq R_0$. For small data and $\theta=1/2$ we also give an explicit stage bound for a trajectory for every $0<\tau\leq1$.
\end{enumerate}
\end{maintheorem}
Combining parts (1) and (3) we obtain a long-time bound in $V$ for the nonlinear trapezoidal rule started with the implicit Euler half step. For $f_n=(-1)^ng$ its right-hand side vanishes for every $n\geq1$. Only the initial half step involves $g$. This explains the different behavior of $u^n$ and $w^n$ in our example. For a general force, one has to distinguish between the average of its nodal values and its value at the midpoint. We discuss this issue in Corollary~\ref{cor:trapezoid} and Remark~\ref{rem:sampling}.

\subsection{Stabilization}
\begin{maintheorem}[Sharp stabilization]\label{thm:E}
Let $\theta=1/2+c\tau^\alpha$ with $c>0$ and $\alpha>0$.
\begin{enumerate}
\item For the Stokes problem on a bounded smooth planar domain, with $F>0$ and $u^0\in V$ fixed, the endpoint values are bounded in $V$ uniformly over all sufficiently small steps and all forcing sequences satisfying $\sup_n\norm{f_n}\leq F$ if and only if $\alpha\leq1$. Second-order consistency for general smooth solutions requires $\alpha\geq1$.
\item For the Navier-Stokes equations the endpoint values are likewise uniformly bounded for $0<\alpha\leq1$ and arbitrary data. On the disk it fails for $\alpha>1$ even for $u^0=0$ and $F>0$. For $\alpha=1$ the bound is $O(1+c^{-1/2})$, and the power of $c$ is optimal on the disk as $c\downarrow0$.
\item Let $\alpha=1$ and suppose $u\in C^3([0,T];\D(A))$ solves the projected equations with $u^0=u(0)$ and $f_n=f(t_n+\theta\tau)$. Then $\max_{n\tau\leq T}\norm{u^n-u(t_n)}_V\leq C_T\tau^2$.
\end{enumerate}
\end{maintheorem}
Notice the difference between Theorems~\ref{thm:D} and~\ref{thm:E}. Take $\alpha=1$, $u^0=0$ and $F>0$ on the disk. As $c$ decreases to zero, the bound for $w^n$ remains finite, whereas the best bound for $u^n$ over this class of forces tends to infinity.
\begin{table}[htbp]
\centering
\caption{Long-time behaviour in $V$ of the one-leg scheme \eqref{eq:scheme} for forcing bounded in $H$. For the Stokes growth rate we take $F=1$ and $u^0=0$. Here ``bounded'' means bounded uniformly in $n$ and in all sufficiently small $\tau$ in terms of the size of the data.}\label{tab:summary}
\small
\setlength{\tabcolsep}{.0125\linewidth}
\begin{tabular}{@{}>{\raggedright\arraybackslash}p{0.135\linewidth}>{\raggedright\arraybackslash}p{0.17\linewidth}>{\raggedright\arraybackslash}p{0.36\linewidth}>{\raggedright\arraybackslash}p{0.26\linewidth}@{}}
\toprule
Scheme & Problem & Endpoint values $u^n$ & Stage values $w^n$\\
\midrule
$\theta=\frac12$ & Stokes & worst case $\sim\psi_*\sqrt{t_n/\nu}$ (Theorem~\ref{thm:A}) & bounded (Theorem~\ref{thm:D})\\\addlinespace[2pt]
 & Navier-Stokes & no bound on the disk (Theorems~\ref{thm:A} and~\ref{thm:B}) & bounded for arbitrary data (Theorem~\ref{thm:D})\\\addlinespace[2pt]
& Stokes, bounded spectrum & uniform in $\Lambda$ iff $\tau\sqrt\Lambda\lesssim1$ (Theorem~\ref{thm:C}) & uniform in $\Lambda$ (Theorem~\ref{thm:ext-stage})\\\addlinespace[2pt]
 & Navier-Stokes, spectral Galerkin & $\tau\sqrt\Lambda\lesssim1$ suffices and is necessary on the disk (Theorem~\ref{thm:gal-upper}) & uniform in $\Lambda$ (Theorem~\ref{thm:gal-upper})\\
\midrule
$\theta=\frac12+c\tau^\alpha$ & Stokes & bounded iff $\alpha\leq1$ (Theorem~\ref{thm:E}) & uniform in $\theta$ (Theorem~\ref{thm:midpoint-stage})\\\addlinespace[2pt]
 & Navier-Stokes & bounded for $\alpha\leq1$, sharp on the disk (Theorem~\ref{thm:E}) & uniform in $\theta$ (Theorem~\ref{thm:D})\\
\bottomrule
\end{tabular}
\end{table}

\section{Preliminaries and the alternating response}\label{sec:prelim}

\subsection{Functional setting}
Let $\Omega\subset\rr^2$ be a bounded domain with a smooth boundary and let $\nu>0$. By $H$ we denote the closure in $L^2(\Omega)^2$ of the space of smooth, compactly supported, divergence-free vector fields, and we put $V=H\cap H^1_0(\Omega)^2$. We write $\ip{\cdot}{\cdot}$ and $\norm{\cdot}$ for the inner product and the norm of $L^2(\Omega)^2$, and we equip $V$ with the norm $\norm{v}_V=\norm{\nabla v}$. Further, $P$ is the Leray projection onto $H$, $A=-P\Delta$ is the positive self-adjoint Stokes operator, and $B(a,b)=P\left((a\cdot\nabla)b\right)$, understood in the weak sense when necessary. Since the boundary is smooth, we have $\D(A)=H^2(\Omega)^2\cap V$ and $\D(A^{1/2})=V$, and $A$ has a compact inverse. Denoting by $\lambda_1>0$ its smallest eigenvalue, we have the Poincar\'e-type inequalities
\begin{equation}\label{eq:poincare}
\norm{v}_V^2\geq\lambda_1\norm{v}^2,\quad \norm{Av}^2\geq\lambda_1\norm{v}_V^2 .
\end{equation}
We write $b(a,v,w)=\langle B(a,v),w\rangle$. For $a,v,w\in V$ we have $b(a,v,w)=-b(a,w,v)$ and, in particular, $b(a,v,v)=0$. For $v\in V$ and $w\in\D(A)$ we shall use the two-dimensional estimates~\cite{Temam}
\begin{align}
\norm{v}_{L^4}^2&\leq C_L\norm{v}\,\norm{v}_V,\label{eq:lady}\\
\abs{b(w,w,Aw)}&\leq C_\Omega\norm{w}^{1/2}\norm{w}_V\norm{Aw}^{3/2}.\label{eq:conv}
\end{align}
To obtain \eqref{eq:conv} we use H\"older's inequality, \eqref{eq:lady} and the interpolation estimate $\norm{\nabla w}_{L^4}^2\leq C\norm{w}_V\norm{w}_{H^2}$ together with Stokes regularity. Here, the estimate for $\nabla w$ is the $H^1$ version of the interpolation inequality, since the trace of $\nabla w$ does not need to vanish. By Young's inequality, there exists a $K_\nu>0$ such that
\begin{equation}\label{eq:young}
2\abs{b(w,w,Aw)}\leq\frac\nu2\norm{Aw}^2+K_\nu\norm{w}^2\norm{w}_V^4 .
\end{equation}

\subsection{The one-leg scheme}\label{sec:scheme}
A \emph{trajectory} is a sequence $(u^n)\subset V$ with stages $w^n\in\D(A)$ satisfying \eqref{eq:scheme}. Put $\delta=\theta-1/2$ and $d^n=u^{n+1}-u^n$. For $X=H,V$ the stage definition gives
\begin{equation}\label{eq:identity}
2\ip{d^n}{w^n}_X=\norm{u^{n+1}}_X^2-\norm{u^n}_X^2+2\delta\norm{d^n}_X^2 ,
\end{equation}
which shows that the parameter $\delta$ controls the numerical dissipation of the scheme. We distinguish between \eqref{eq:question} for a fixed $\tau$ and a bound that is also uniform with respect to all sufficiently small $\tau$. Since the forcing is allowed to be nonautonomous, we make no assertions about attractors.

At each step, we have to solve a stationary nonlinear equation for the stage. Note the following results showing that a bound on one solution is enough to prove the uniqueness for a sufficiently small step.
\begin{lemma}[Stage uniqueness]\label{lem:unique}
Let $u^n\in V$ and $f_n\in H$, and suppose that a stage solution $w\in\D(A)$ of \eqref{eq:scheme} satisfies $\norm{w}_V\leq R$. If $1/(\theta\tau)>C_L^2R^2/(2\nu)$, then it is the unique stage solution in $V$ in the weak sense. Consequently, $u^{n+1}$ is unique as well.
\end{lemma}
\begin{proof}
Let $\widetilde w$ be another stage and $h=\widetilde w-w$. Since $(u^{n+1}-u^n)/\tau=(w-u^n)/(\theta\tau)$, the difference of the two stage equations paired with $h$ gives, thanks to the antisymmetry of $b$,
\[
\frac1{\theta\tau}\norm{h}^2+\nu\norm{h}_V^2=-b(h,w,h).
\]
By \eqref{eq:lady} and Young's inequality, the right-hand side is bounded by
\[
 (\nu/2)\norm{h}_V^2+\left(C_L^2R^2/(2\nu)\right)\norm{h}^2.
\]
Therefore, the strict inequality in the assumption implies $h=0$.
\end{proof}

\subsection{The linear midpoint scheme}\label{sec:framework}
Linear estimates are easiest to state for an abstract operator. In the rest of this section and in Section~\ref{sec:worst}, unless otherwise stated, $A$ is a positive self-adjoint operator with compact inverse in an infinite-dimensional real Hilbert space $H$. Its eigenvalues $0<\lambda_1\leq\lambda_2\leq\dots$ tend to infinity and its eigenvectors $\phi_j$ form an orthonormal basis. In addition, in results involving complex data, we use the complexification of $H$. We set $V=\D(A^{1/2})$, with $\norm v_V=\norm{A^{1/2}v}$, and write $v_j=\ip{v}{\phi_j}$. The linear midpoint scheme is
\begin{equation}\label{eq:ext-lin}
\frac{u^{n+1}-u^n}{\tau}+\nu Aw^n=f_n,\quad w^n=\tfrac12(u^{n+1}+u^n),
\end{equation}
that is, \eqref{eq:scheme} with $\theta=1/2$ and $B=0$. It can be solved in two substeps,
\begin{equation}\label{eq:resolvent}
w^n=\left(I+\tfrac12\nu\tau A\right)^{-1}\left(u^n+\tfrac\tau2f_n\right),\quad u^{n+1}=2w^n-u^n,
\end{equation}
the implicit Euler half step and extrapolation of \cite{BT20}. Let
\[
q(z)=\frac{z-2}{z+2}=-R(z),\quad z_j=\nu\tau\lambda_j,\quad q_j=q(z_j).
\]
Then, in the eigenbasis, \eqref{eq:resolvent} becomes
\begin{equation}\label{eq:ext-modal}
u^{n+1}_j=-q_j\,u^n_j+\frac{2\tau}{2+z_j}\,f_{n,j}.
\end{equation}
Notice that $q(z)=R(4/z)$. Thus, on multiplying the solution by $(-1)^n$, a mode with $z\gg1$ decays at the rate corresponding to $4/z\ll1$ and the alternating force becomes constant. We shall use the estimates
\begin{align}
\abs{q(z)}&\leq\e^{-z} && (0<z\leq2),\label{eq:ext-qsmall}\\
0\leq q(z)\leq\e^{-4/(z+2)},\quad q(z)&\leq\e^{-4/z} && (z\geq2).\label{eq:ext-qlarge}
\end{align}
Indeed, for $0<z<2$ we have $-\log\abs{q(z)}=2\artanh(z/2)\geq z$, while $q(z)=1-4/(z+2)$ for all $z>0$. Moreover, for $z>2$ we have $-\log q(z)=2\artanh(2/z)\geq4/z$.

\subsection{Resonance at the alternating frequency}\label{sec:resonance}
Take $u^0=0$ and $f_n=(-1)^ng$, the midpoint values of $\sin(\pi t/\tau)g$ for $g\in H$. Setting $u_j^n=(-1)^{n-1}y_j^n$ in \eqref{eq:ext-modal} gives a geometric sum with ratio $q_j$. Since $1-q_j=4/(2+z_j)$,
\begin{align}
u_j^n&=(-1)^{n-1}\tfrac\tau2\,g_j\left(1-q_j^n\right),\label{eq:mode}\\
\norm{u^n}_V^2&=\frac{\tau^2}{4}\sum_{j\geq1}\lambda_j\abs{g_j}^2\left(1-q_j^n\right)^2 .\label{eq:ext-series}
\end{align}
For each fixed mode, the sign-corrected coefficient tends to $\tau g_j/2$ and this can take many steps when $\lambda_j$ is large. Also, the regularity of $g$ determines whether the resulting gradient remains bounded.
\begin{proposition}[Resonant response]\label{prop:ext-scale}
Let $f_n=(-1)^ng$ with $g\in H$, $u^0=0$ and $\nu,\tau>0$. Then the solution of \eqref{eq:ext-lin} has the following properties.
\begin{enumerate}
\item We have $\norm{u^n}\leq\tau\norm g$ for all $n$, and $(-1)^{n-1}u^n\to\frac\tau2\,g$ in $H$ as $n\to\infty$.
\item If $g\in V$, then $\norm{u^n}_V\leq\tau\norm{g}_V$ for all $n$ and $\norm{u^n}_V\to\frac\tau2\norm{g}_V$.
\item If $g\notin V$, then $\norm{u^n}_V\to\infty$.
\item The stages satisfy, for all $n\geq0$,
\begin{equation}\label{eq:stagemode}
\ip{w^n}{\phi_j}=(-1)^n\,\frac{\tau g_j\,q_j^n}{2+z_j},\quad\norm{w^n}_V\leq\min\Big\{\sqrt{\frac{\tau}{8\nu}},\,\frac{1}{\nu\sqrt{\lambda_1}}\Big\}\,\norm g .
\end{equation}
\end{enumerate}
\end{proposition}
\begin{proof}
Since $\abs{q_j}<1$, we have $(1-q_j^n)^2\leq4$ and $q_j^n\to0$ for every $j$. Hence, (1) and (2) follow from \eqref{eq:mode}, \eqref{eq:ext-series} and dominated convergence, while Fatou's lemma applied to \eqref{eq:ext-series} gives (3). As for (4), by \eqref{eq:mode} we have
\[
\ip{w^n}{\phi_j}=\tfrac12\left(u^n_j+u^{n+1}_j\right)=(-1)^n\,\tfrac\tau4\,g_j\,q_j^n\left(1-q_j\right)=(-1)^n\,\frac{\tau g_j\,q_j^n}{2+z_j} .
\]
Moreover, $\lambda_j\tau^2/(2+z_j)^2=(\tau/\nu)\,z_j/(2+z_j)^2$ does not exceed $\tau/(8\nu)$, because $(2+z)^2\geq8z$, and neither does it exceed $1/(\nu^2\lambda_j)\leq1/(\nu^2\lambda_1)$. Summing over $j$ we obtain the bound in \eqref{eq:stagemode}, which concludes the proof.
\end{proof}
It turns out that the assumption $f_n=(-1)^ng$ can be considerably weakened if we are interested only in the failure of \eqref{eq:question}. In fact, we need very little information about the sequence $(f_n)$.
\begin{lemma}[Alternating mean of the force]\label{lem:alternating}
Let $A$ be as in Section~\ref{sec:framework} and consider the linear midpoint scheme \eqref{eq:ext-lin} with $\nu,\tau>0$. If
\begin{equation}\label{eq:average}
\frac1N\sum_{n=0}^{N-1}(-1)^nf_n\longrightarrow g_*\quad\text{in }H\ \text{as } N\to\infty,\quad g_*\notin V,
\end{equation}
then $\sup_n\norm{u^n}_V=\infty$ for every $u^0\in V$.
\end{lemma}
\begin{proof}
Assume, to the contrary, that $\norm{u^n}_V\leq M$ for all $n$. We multiply the scheme by $(-1)^n$ and sum over $n=0,\dots,N-1$. Since $w^n=(u^{n+1}+u^n)/2$, the sum of the stages telescopes,
\[
\sum_{n=0}^{N-1}(-1)^nw^n=\tfrac12\left(u^0+(-1)^{N-1}u^N\right),
\]
and therefore the viscous term divided by $N$ tends to zero in $V'$, because $A:V\to V'$ is bounded. Now, consider the sequence
\[
q_N=\frac1{N\tau}\sum_{n=0}^{N-1}(-1)^n\left(u^{n+1}-u^n\right).
\]
The assumed bound gives $\norm{q_N}_V\leq2M/\tau$. The summed equation and \eqref{eq:average} give $q_N\to g_*$ in $V'$. A weakly convergent subsequence in $V$ must have this same limit, contradicting $g_*\notin V$.
\end{proof}
\begin{lemma}[Nonresonant harmonics]\label{lem:harmonic}
For a complex forcing $f_n=\e^{i\omega n}g$ with $g\in H$ and $\omega\not\equiv\pi\pmod{2\pi}$, the midpoint solution with zero initial data satisfies
\[
\sup_n\norm{u^n}_V\leq\frac{2\norm{g}}{\nu\sqrt{\lambda_1}\,\abs{\cos(\omega/2)}} .
\]
The same bound holds for the real and imaginary parts of $\e^{i\varphi}f_n$ with any real phase $\varphi$.
\end{lemma}
\begin{proof}
We complexify the Hilbert space and look for a particular solution with coefficients $c_j\e^{i\omega n}$. Inserting it into \eqref{eq:ext-modal} we find
\[
c_j=\frac{\tau g_j\,\e^{-i\omega/2}}{2i\sin(\omega/2)+\nu\tau\lambda_j\cos(\omega/2)},
\]
and thus $\norm{c}_V\leq\norm{g}/(\nu\sqrt{\lambda_1}\abs{\cos(\omega/2)})$. By the spectral theorem, the homogeneous propagator has an operator norm at most one on $V$. Subtracting the homogeneous solution from the initial value $c$ we obtain the bound asserted. The last statement follows by linearity.
\end{proof}

\subsection{A weighted estimate}\label{sec:weighted}
Now, for any given eigenfunction we can calculate the largest possible response to a bounded force. However, it is less obvious whether we can improve the estimate by exciting several modes at different time levels. To this end, we introduce weights in the Cauchy-Schwarz inequality. Their choice will be made in Section~\ref{sec:worst}. For $\lambda\in\sigma(A)$ put $z=\nu\tau\lambda$ and $r_\lambda=|R(z)|=|q(z)|$.
\begin{lemma}[Weighted estimate]\label{lem:weighted}
Let $(u^m)$ be the solution of \eqref{eq:ext-lin} with $u^0=0$, and let $\mu_0,\dots,\mu_{n-1}$ be positive numbers. Then
\begin{equation}\label{eq:ext-weighted}
\norm{u^n}_V^2\leq\frac{\tau}{2\nu}\left(\sum_{i=0}^{n-1}\mu_i\right)
\sup_{\lambda\in\sigma(A)}\left[(1-r_\lambda^2)\sum_{i=0}^{n-1}\frac{r_\lambda^{2i}}{\mu_i}\right]\max_{m<n}\norm{f_m}^2 .
\end{equation}
\end{lemma}
\begin{proof}
By \eqref{eq:ext-modal} we have $u^n_j=\sum_{i=0}^{n-1}\frac{2\tau}{2+z_j}(-q_j)^if_{n-1-i,j}$. Hence, by the Cauchy-Schwarz inequality with respect to $i$,
\[
\lambda_j\abs{u^n_j}^2\leq\left(\frac{4\tau^2\lambda_j}{(2+z_j)^2}\sum_{i=0}^{n-1}\frac{q_j^{2i}}{\mu_i}\right)\left(\sum_{i=0}^{n-1}\mu_i\abs{f_{n-1-i,j}}^2\right).
\]
Since $4\tau^2\lambda_j/(2+z_j)^2=\tau(1-r_{\lambda_j}^2)/(2\nu)$, we can estimate the first factor by its supremum and sum the second with respect to $j$. For an operator with continuous spectrum, we apply the same inequality in the spectral representation and integrate with respect to the spectral measure.
\end{proof}

\subsection{Azimuthal flows on the disk}\label{sec:azimuthal}
We can now consider the disk $\Omega=\{x\in\rr^2:\abs{x}<1\}$. Let $\Haz$ be the subspace of rotationally equivariant solenoidal fields in $H$. This field has the form $v(r)e_\varphi$. Indeed, incompressibility gives $rv_r=\mathrm{const}$ for the radial component. Also, due to square integrability, this constant must vanish. Since the Stokes-solvent commutes with rotations, it leaves $\Haz$ invariant. For a stage $w=v(r)e_\varphi\in\D(A)$ the convective acceleration is directed towards the center,
\[
(w\cdot\nabla)w=-\frac{v(r)^2}{r}\,e_r,
\]
and has zero Leray projection. To see this, average a solenoidal test field over rotations. Its average is azimuthal and hence orthogonal to the radial acceleration. Also, the projection is well defined, since $w\in H^2(\Omega)^2$ gives $(w\cdot\nabla)w\in L^2(\Omega)^2$.

Consequently, we have the following.
\begin{lemma}[Azimuthal trajectories]\label{lem:azimuthal}
Let $\Omega$ be the unit disk, $u^0\in\Haz\cap V$ and $(f_n)\subset\Haz$. Then the solution of the linear midpoint scheme \eqref{eq:resolvent} satisfies $u^n\in\Haz\cap V$ and $w^n\in\Haz\cap\D(A)$ for all $n$, and it is a trajectory of the Navier-Stokes midpoint scheme, that is, of \eqref{eq:scheme} with $\theta=1/2$.
\end{lemma}
\begin{proof}
The resolvent $(I+\frac12\nu\tau A)^{-1}$ maps $\Haz$ into $\Haz\cap\D(A)$. Hence, by induction, $w^n\in\Haz\cap\D(A)$ and $u^{n+1}=2w^n-u^n\in\Haz\cap V$. Since $B(w^n,w^n)=0$, the linear and nonlinear schemes coincide along this sequence.
\end{proof}
Moving forward, we note that the eigenfunctions on this subspace can be written explicitly. If $\alpha_j$ is the $j$th positive zero of the Bessel function $J_1$, then
\begin{equation}\label{eq:bessel}
\lambda_j=\alpha_j^2,\quad \phi_j(r,\varphi)=\frac{J_1(\alpha_jr)}{\sqrt\pi\,\abs{J_2(\alpha_j)}}\,e_\varphi,\quad \alpha_j\sim\pi j,
\end{equation}
where the enumeration refers only to the azimuthal subspace. Indeed, the radial equation is $-v''-r^{-1}v'+r^{-2}v=\lambda v$ with the regularity condition at zero and $v(1)=0$. Its solutions regular at the origin are multiples of $J_1(\sqrt\lambda\,r)$. Completeness follows by restriction of the compact self-adjoint Stokes resolvent to the invariant subspace $\Haz$. The normalization is a consequence of $\int_0^1rJ_1(\alpha_jr)^2\diff r=J_2(\alpha_j)^2/2$ \cite[\S10.22]{DLMF}. In particular, the asymptotics of the zeros \cite[\S10.21]{DLMF} give $\alpha_{j+1}/\alpha_j\to1$ as $j\to\infty$.

\section{Instability of the endpoint values}\label{sec:endpoints}

\subsection{The best asymptotic constant}\label{sec:worst}
Let us first see what can be obtained by the usual energy argument.
\begin{proposition}[Energy bound]\label{prop:ext-energy}
Every solution of \eqref{eq:ext-lin} with $u^0\in V$ and $\sup_m\norm{f_m}\leq F$ satisfies
\[
\norm{u^n}_V^2\leq\norm{u^0}_V^2+\frac{F^2}{2\nu}\,t_n,\quad n\geq0 .
\]
\end{proposition}
\begin{proof}
We test \eqref{eq:ext-lin} with $2\tau Aw^n$ and use \eqref{eq:identity} with $\delta=0$, obtaining
\[
\norm{u^{n+1}}_V^2-\norm{u^n}_V^2+2\nu\tau\norm{Aw^n}^2=2\tau\ip{f_n}{Aw^n}\leq2\nu\tau\norm{Aw^n}^2+\frac{\tau}{2\nu}\norm{f_n}^2 .
\]
Summation over the first $n$ steps gives the claim.
\end{proof}
It follows that $\mathcal G_n\leq\sqrt{t_n/(2\nu)}$. We now show that, under a mild assumption on the spectrum, the exponent of $t_n$ is optimal. We can also determine how much one can improve the constant $1/\sqrt2$.

\begin{theorem}[Exact worst-case growth]\label{thm:ext-sharp}
Let $\mathcal G_n$ be defined by \eqref{eq:Gn} for the linear scheme and put $B_n(r)=\sum_{i=0}^{n-1}r^i$. For $n\geq1$,
\begin{equation}\label{eq:envelope}
\mathcal G_n\leq \sqrt{\frac{\tau}{2\nu}}\max_{0\leq r\leq1}\sqrt{1-r^2}\,B_n(r).
\end{equation}
In addition, for each $n$ equality is possible for a suitable positive spectrum. With $x_*$ and $\psi_*$ as in Theorem~\ref{thm:A}, we moreover have
\begin{equation}\label{eq:ext-upper}
\mathcal G_n\leq\psi_*\sqrt{1+\frac{(\log 4)^2}{12n^2}}\sqrt{\frac{t_n}{\nu}},\quad n\geq2 .
\end{equation}
If, moreover, $\lambda_{j+1}/\lambda_j\to1$ as $j\to\infty$, then
\begin{equation}\label{eq:ext-sharp}
\lim_{n\to\infty}\frac{\mathcal G_n}{\sqrt{t_n/\nu}}=\psi_*,
\end{equation}
and the limit is realized by the forcings $f_m=(-1)^m\phi_{j(n)}$, which are the midpoint samples of $\sin(\pi t/\tau)\phi_{j(n)}$, with $\nu\tau\lambda_{j(n)}\sim4n/x_*$.
\end{theorem}
\begin{proof}
Observe that for $n=1$, \eqref{eq:envelope} follows from \eqref{eq:ext-weighted}. Now, for $n\geq2$, let $r$ maximize the response of one mode, that is, $(1-r^2)B_n(r)^2$. The derivative at zero is positive and the value at one is zero, so $0<r<1$ and $(1-r^2)B_n'(r)=rB_n(r)$. We use the same $r$ to choose the weights $\mu_i=r^i$ in \eqref{eq:ext-weighted}. The expression in the spectral supremum is $P(r_\lambda^2)$, where
\[
 P(s)=(1-s)\sum_{i=0}^{n-1}(s/r)^i
 =1+(1-r)\sum_{i=1}^{n-1}r^{-i}s^i-r^{1-n}s^n .
\]
Indeed, $P'(r^2)=-B_n(r)+(1-r^2)B_n'(r)/r=0$. By Descartes' rule of signs, $P'$ has at most one positive zero. Since $P'(0)>0$ and its leading coefficient is negative, $P$ reaches its maximum at $r^2$. Thus, the product of the two factors in \eqref{eq:ext-weighted} is at most $(1-r^2)B_n(r)^2$. We achieve equality in a scalar mode with $|R|=r$ using a constant force if $R\geq0$ and an alternating force if $R<0$.

To find the large-$n$ behavior, put $x=-n\log r$, $v=x/(2n)$, and $\psi(x)=(1-\e^{-x})/\sqrt{x}$. After division by $\sqrt{t_n/\nu}$ the right-hand side of \eqref{eq:envelope} becomes $\psi(x)\sqrt{v\coth v}$. Writing $B_n(r)=(1-r^n)/(1-r)$ in the equation for $r$ gives $1-r^n=nr^{n-1}(1-r^2)$, or
\[
 \e^x-1=2n\sinh(x/n)\leq4\sinh(x/2),
\]
where we used the fact that $\sinh y/y$ is increasing for $y>0$ and $n\geq2$. Since $\e^x-1=2\e^{x/2}\sinh(x/2)$, we get $x\leq\log4$. Also, $v\coth v\leq1+v^2/3$, as the derivative of $(1+v^2/3)\sinh v-v\cosh v$ is $v(v\cosh v-\sinh v)/3\geq0$. Finally, $\psi'$ has the sign of $1+2x-\e^x$, giving $\max_{x>0}\psi(x)=\psi_*$. These inequalities prove \eqref{eq:ext-upper}.

For the lower bound, choose the largest $\lambda_{j(n)}\leq4n/(\nu\tau x_*)$ for all large $n$. The spectral ratio hypothesis gives $x_n=4n/(\nu\tau\lambda_{j(n)})\to x_*$. For $f_m=(-1)^m\phi_{j(n)}$, \eqref{eq:mode} and $q(z)^n\leq\e^{-4n/z}$ for $z=\nu\tau\lambda_{j(n)}>2$ yield
\[
 \frac{\norm{u^n}_V}{\sqrt{t_n/\nu}}=\frac{1-q(z)^n}{\sqrt{x_n}}\geq\psi(x_n).
\]
Together with \eqref{eq:ext-upper} this gives \eqref{eq:ext-sharp}.
\end{proof}
Thus, we see that the best asymptotic constant is $\sqrt2\,\psi_*=0.9025\ldots$ times the one obtained by the energy method. For the nonlinear problem on the disk we can realize the same growth by choosing an azimuthal eigenfunction. We have to check that the corresponding trajectory is unique.
\begin{corollary}[Navier-Stokes on the disk]\label{cor:ext-disk}
Let $\Omega$ be the unit disk, $\nu,F>0$ and $0<\tau<4\sqrt2\,\nu/(C_LF)$, with $C_L$ from \eqref{eq:lady}. For every $j$, the forcing $f(t)=F\sin(\pi t/\tau)\phi_j$, with $\phi_j$ from \eqref{eq:bessel}, is smooth on $[0,\infty)\times\overline\Omega$ and satisfies $\sup_t\norm{f(t)}=F$. Moreover, the Navier-Stokes midpoint scheme with $u^0=0$ has a unique trajectory for it. Choosing $j=j(n)$ as in Theorem~\ref{thm:ext-sharp} among the azimuthal modes, we have
\[
\lim_{n\to\infty}\frac{\norm{u^n}_V}{F\sqrt{t_n/\nu}}=\psi_* .
\]
\end{corollary}
\begin{proof}
Lemma~\ref{lem:azimuthal} gives an azimuthal trajectory. By \eqref{eq:stagemode}, $\norm{w^m}_V\leq F\sqrt{\tau/(8\nu)}$ at every step. The stated restriction on $\tau$ therefore gives uniqueness by Lemma~\ref{lem:unique}. Since $\alpha_{j+1}/\alpha_j\to1$, Theorem~\ref{thm:ext-sharp} applied on $\Haz$ gives the limit.
\end{proof}
\begin{remark}\label{rem:ext-sharp}
(i) The hypothesis $\lambda_{j+1}/\lambda_j\to1$ holds whenever $\lambda_j\sim cj^p$ for some $c,p>0$. In particular, it holds for the Stokes operator on every bounded smooth domain $\Omega\subset\rr^2$, whose eigenvalues obey the Weyl-type law $\lambda_j\sim4\pi j/\abs\Omega$ \cite{Ilyin,Metivier}. If the hypothesis is dropped, the proof still gives $\norm{u^n}_V\geq0.54\sqrt{t_n/\nu}$ for every $n\geq2$ for which some eigenvalue satisfies $\frac43n\leq\nu\tau\lambda_j\leq8n$, because $\psi\geq0.54$ on $[1/2,3]$.

(ii) The forcings in Corollary~\ref{cor:ext-disk} belong to $\D(A)$ at every time. Their maximum $V$ norm, $F\sqrt{\lambda_{j(n)}}$, grows with the horizon.
\end{remark}

\subsection{The case of a bounded spectrum}\label{sec:cfl}
In this part, we investigate what happens in the case of a bounded spectrum. Take $A$ positive self-adjoint with spectral extrema $\lambda_1=\min\sigma(A)>0$ and $\Lambda=\max\sigma(A)<\infty$. We have the following theorem. 
\begin{theorem}[Exact norm for bounded spectra]\label{thm:cfl}
For every $\nu,\tau>0$, the largest gradient for $\sup_m\norm{f_m}\leq1$ and $u^0=0$, taken as a supremum over all time levels, satisfies
\begin{equation}\label{eq:cfl-exact}
 \mathcal G_\infty=\sup_{n\geq0}\mathcal G_n
 =\max\left\{\frac{1}{\nu\sqrt{\lambda_1}},\,\frac{\tau\sqrt{\Lambda}}2\right\}.
\end{equation}
\end{theorem}
\begin{proof}
Let $\rho=\max_{\lambda\in\sigma(A)}r_\lambda<1$. Here we can use $\mu_i=\rho^i$ for all horizons if $\rho>0$. Extending both sums in \eqref{eq:ext-weighted} to infinity and noting that $(1-s)/(1-s/\rho)$ increases on $[0,\rho^2]$, we have
\[
 \mathcal G_\infty^2\leq\frac{\tau}{2\nu}\frac{1}{1-\rho}
 \max_{0\leq s\leq\rho^2}\frac{1-s}{1-s/\rho}
 =\frac{\tau}{2\nu}\frac{1+\rho}{1-\rho}.
\]
The identity $(1+|R(z)|)/(1-|R(z)|)=\max\{2/z,z/2\}$ gives the upper bound in \eqref{eq:cfl-exact}. When $\rho=0$, $A=2I/(\nu\tau)$ and $u^{n+1}=\tau f_n/2$.

To see where the two terms come from, take a fixed unit vector $g$. Constant forcing gives $u^n\to\nu^{-1}A^{-1}g$. Alternating forcing gives $(-1)^{n-1}u^n\to\tau g/2$ by the operator version of \eqref{eq:mode}. These limits hold in $V$ because $A$ is bounded and $\rho<1$. The suprema over $g$ are $\nu^{-1}\norm{A^{-1/2}}$ and $\tau\norm{A^{1/2}}/2$, respectively. By the spectral theorem these are the two terms of \eqref{eq:cfl-exact}, even when one of the extrema is not an eigenvalue.
\end{proof}
\begin{corollary}[A restriction of CFL type is necessary and sufficient]\label{cor:cfl}
Let $A_h$ be positive self-adjoint on finite-dimensional spaces, with $\inf_h\lambda_{1,h}>0$ and largest eigenvalues $\Lambda_h$. By \eqref{eq:cfl-exact}, $\sup_h\mathcal G_\infty(\tau(h),A_h)<\infty$ if and only if
\[
\sup_h\,\tau(h)\sqrt{\Lambda_h}<\infty .
\]
\end{corollary}
\begin{corollary}[Spectral Galerkin method on the disk]\label{cor:galerkin}
For a bounded smooth planar domain, let $H_\Lambda$ be the span of the Stokes eigenfunctions with eigenvalues at most $\Lambda$ and $P_\Lambda$ the orthogonal projection onto $H_\Lambda$. Consider the midpoint scheme in $H_\Lambda$,
\begin{equation}\label{eq:galerkin}
\frac{u^{n+1}-u^n}{\tau}+\nu Aw^n+P_\Lambda B(w^n,w^n)=P_\Lambda f_n,\quad w^n=\tfrac12(u^{n+1}+u^n).
\end{equation}
Suppose now that $\Omega$ is the unit disk, $\Lambda\geq\alpha_1^2$ and $\alpha_J^2$ is the largest azimuthal eigenvalue at most $\Lambda$.
Let $F>0$ and $0<\tau<4\sqrt2\,\nu/(C_LF)$. Then, for forcing $f(t)=F\sin(\pi t/\tau)\phi_J$ and $u^0=0$, the scheme has a unique trajectory, and
\[
\lim_{n\to\infty}\norm{u^n}_V=\frac\tau2\,\alpha_J\,F,\quad\text{where}\quad\frac{\alpha_J^2}{\Lambda}\to1\quad\text{as }\Lambda\to\infty .
\]
\end{corollary}
\begin{proof}
As in Corollary~\ref{cor:ext-disk}, the linear trajectory generated by $f_n=(-1)^nF\phi_J$ stays in the span of $\phi_J\in\Haz\cap\D(A)\cap H_\Lambda$, where the nonlinear term vanishes. Hence, it solves the Galerkin scheme, and its limit follows from \eqref{eq:mode} and $\abs{q_J}<1$. Moreover, the proof of Lemma~\ref{lem:unique} applies verbatim in $H_\Lambda$, since $\ip{P_\Lambda B(a,b)}{h}=b(a,b,h)$ for $h\in H_\Lambda$, and the stage bound $\norm{w^n}_V\leq F\sqrt{\tau/(8\nu)}$ gives uniqueness under the stated restriction. Finally, $\alpha_J\leq\sqrt\Lambda<\alpha_{J+1}$ and $\alpha_{J+1}/\alpha_J\to1$ by \eqref{eq:bessel}.
\end{proof}
\begin{remark}[Fully discrete schemes]\label{rem:cfl}
(i) For quasi-uniform finite elements the inverse inequality gives $\Lambda_h\lesssim h^{-2}$. If $\Lambda_h\asymp h^{-2}$, the necessary and sufficient linear condition is $\tau\lesssim h$. Corollary~\ref{cor:galerkin} gives necessity for the nonlinear spectral Galerkin method on the disk. We return to sufficiency in Section~\ref{sec:recover}.

(ii) The finite-time lower bound in Theorem~\ref{thm:ext-sharp} uses an eigenvalue near $4n/(\nu\tau x_*)$. A cutoff alone cannot ensure such a mode. For example, take $\nu=\tau=1$ and $A=\operatorname{diag}(1,\Lambda)$ with $\Lambda>2$. The scalar convolution gives $|u^n_1|\leq1$ and $\sqrt{\Lambda}|u^n_2|\leq2n/\sqrt{\Lambda}$. Thus, $\mathcal G_n$ stays bounded at $n=\lfloor\sqrt{\Lambda}\rfloor$ even as $\Lambda\to\infty$.
\end{remark}

\subsection{A single smooth forcing}\label{sec:counter}
We now turn to the construction of the force in Theorem~\ref{thm:B}. By Proposition~\ref{prop:ext-scale} it suffices, for a given step, to choose a smooth azimuthal field which does not vanish on the boundary and to change its sign at every step. The simplest such field is the rigid rotation
\[
g(x,y)=(-y,x)=r\,e_\varphi .
\]
This field is smooth and divergence free and has a vanishing normal trace, but its tangential trace on the unit circle equals one. Consequently, $g\in\Haz\setminus V$. Using $\left(r^2J_2(\alpha_jr)\right)'=\alpha_jr^2J_1(\alpha_jr)$ we find its coefficients in the basis \eqref{eq:bessel},
\begin{equation}\label{eq:gcoeff}
g_j=\ip{g}{\phi_j}=\frac{2\sqrt\pi}{\alpha_j}\sgn\left(J_2(\alpha_j)\right),\quad \lambda_jg_j^2=4\pi .
\end{equation}
It follows that the $j$th summand in the expression for $\norm{u^n}_V^2$ is simply $\pi\tau^2(1-q_j^n)^2$. Hence, in order to find the rate of growth, we have to determine how many of these terms are of order one. As we shall see, their number is proportional to $\sqrt n$.
\begin{proposition}[Exact growth for resonant forcing]\label{prop:growth}
Let $\Omega$ be the unit disk, $g=re_\varphi$, $f_n=(-1)^ng$ and $u^0=0$, and let $\tau,\nu>0$ be fixed. Then the azimuthal midpoint trajectory satisfies $\norm{u^n}\to\tau\sqrt{\pi/8}$ and
\begin{equation}\label{eq:growth}
\norm{u^n}_V\sim C_*\,\tau^{3/4}\nu^{-1/4}n^{1/4},\quad C_*=\sqrt{2\sqrt\pi\,(2-\sqrt2)}=1.441027\ldots
\end{equation}
as $n\to\infty$.
\end{proposition}
\begin{proof}
By Proposition~\ref{prop:ext-scale}(1) we have $\norm{u^n}\to\frac\tau2\norm g$, and $\norm{g}^2=\pi/2$. Furthermore, by \eqref{eq:ext-series} and \eqref{eq:gcoeff},
\begin{equation}\label{eq:series}
\norm{u^n}_V^2=\pi\tau^2\sum_{j=1}^\infty\left(1-q_j^n\right)^2 .
\end{equation}
Let $a=4/(\nu\tau\pi^2)$. McMahon's expansion $\alpha_j=\pi(j+\frac14)+O(1/j)$ \cite[\S10.21(vi)]{DLMF} gives $1-q_j=(a/j^2)(1+O(1/j))$. In particular, putting $x_j=j/\sqrt{an}$ we have
\[
 n\log q_j=-\frac{an}{j^2}+O\left(\frac{n}{j^3}\right)
           =-\frac{1}{x_j^2}+O(n^{-1/2})
\]
uniformly for $x_j$ in compact subsets of $(0,\infty)$. The finitely many indices with $q_j<0$ contribute $O(1)$. For the others, Bernoulli's inequality gives $(1-q_j^n)^2\leq\min(1,Cn^2/j^4)$. After division by $\sqrt{an}$ the sum for $x_j<\varepsilon$ is $O(\varepsilon)+O(n^{-1/2})$, while the sum for $x_j>L$ is $O(L^{-3})$. We can therefore pass to the limit in the Riemann sum and obtain
\[
\frac1{\sqrt{an}}\sum_j\left(1-q_j^n\right)^2\longrightarrow I:=\int_0^\infty\left(1-\e^{-1/x^2}\right)^2\diff x .
\]
It remains to evaluate $I$. Substitution and integration by parts give $\int_0^\infty(1-\e^{-b/x^2})\diff x=\sqrt{\pi b}$ for $b>0$, and expanding the square as $2(1-\e^{-1/x^2})-(1-\e^{-2/x^2})$ we obtain $I=\sqrt\pi(2-\sqrt2)$. Substitution into \eqref{eq:series} yields \eqref{eq:growth}, since $\pi\tau^2\sqrt{an}\,I=2I\,\tau^{3/2}\nu^{-1/2}n^{1/2}$ and $C_*^2=2I$.
\end{proof}
It remains to choose the time dependence of the force. Importantly, for $\tau_k=2^{-k}$ we would like the $k$th harmonic to give the factor $(-1)^n$ at the midpoints. What happens then to all the other harmonics? Let $(a_k)$ be positive with $\sum_k a_k<\infty$ and set
\begin{equation}\label{eq:force}
f(t)=g\sum_{k=1}^\infty a_k\sin(2^k\pi t),\quad \tau_k=2^{-k}.
\end{equation}
The series converges uniformly. If $\sum_k a_k2^{km}<\infty$, it can be differentiated up to $m$ times with uniform convergence, so $f\in C_b^m([0,\infty);C^\infty(\overline\Omega)^2)$. With $a_k=2^{-k^2}$ this holds for every $m$. Now sample the series at the midpoints of the grid with step $\tau_k$. We obtain
\begin{equation}\label{eq:samples}
f_n=a_k(-1)^ng+\sum_{j=1}^{k-1}a_j\sin\left(\pi2^{j-k}(n+\tfrac12)\right)\,g .
\end{equation}
Indeed, for $j=k$ the argument of sine is $\pi(n+1/2)$, whereas for $j>k$ it is an integer multiple of $\pi$. The lower sines have frequencies in $(0,\pi/2]$ on this grid, so their alternating means vanish. Thus, the alternating mean is $a_kg\notin V$. The Lemma~\ref{lem:alternating} already implies the unboundedness of the linear endpoint gradients. Interestingly, we can say considerably more.
\begin{theorem}[Midpoint counterexample]\label{thm:main}
Let $\Omega$ be the unit disk, let $f$ be given by \eqref{eq:force} with a positive summable sequence $(a_k)$, and let $u^0=0$. Then, for all sufficiently large $k$, the midpoint scheme with step $\tau_k=2^{-k}$ has a unique velocity trajectory, and it satisfies
\begin{equation}\label{eq:main}
\sup_n\norm{u^n}<\infty,\quad \lim_{n\to\infty}n^{-1/4}\norm{u^n}_V=a_k\,C_*\,\tau_k^{3/4}\nu^{-1/4}>0 .
\end{equation}
In particular, for $a_k=2^{-k^2}$ the force is smooth and \eqref{eq:question} fails for arbitrarily small time steps.
\end{theorem}
\begin{proof}
By Lemma~\ref{lem:azimuthal} we may solve the linear equations on $\Haz$. The alternating term in \eqref{eq:samples} gives the growth in Proposition~\ref{prop:growth}, multiplied by $a_k$. For the lower harmonics $\abs{\cos(\omega/2)}\geq\cos(\pi/4)$. Hence, Lemma~\ref{lem:harmonic} and $\sum_j a_j<\infty$ give a bound for their sum in $V$ independent of $k$ and $n$. The reverse triangle inequality now gives the limit in \eqref{eq:main}. The alternating term is bounded in $H$ by Proposition~\ref{prop:ext-scale}(1), so the full velocity is also bounded in $H$.

To prove uniqueness, put $M=2\sqrt2\,\norm g\sum_{j\geq1}a_j/(\nu\sqrt{\lambda_1})$. The contribution of the lower harmonics to the stage norm is at most $M$, since the stages are averages of two consecutive values. By \eqref{eq:stagemode},
\[
 \sup_{n\geq0}\norm{w^n}_V\leq M+a_k\sqrt{\frac{\tau_k}{8\nu}}\norm g .
\]
The right-hand side is bounded independently of $k$. We can therefore apply the Lemma~\ref{lem:unique} at every step once $k$ is sufficiently large. This also proves the uniqueness among trajectories that do not need to be azimuthal.
\end{proof}
Theorem~\ref{thm:B} is the special case $a_k=2^{-k^2}$ of Theorem~\ref{thm:main}.
\begin{remark}[Order of limits]\label{rem:order}
Note that with finitely many modes, a purely alternating force leads to a bounded two-cycle. With all modes present, $(-1)^{n-1}u^n$ tends in $H$ to $\tau g/2$. The members of the sequence have zero trace, but the limit has nonzero tangential trace. This gives another way of seeing why the gradients grow.
\end{remark}
\begin{remark}[Which steps are unstable]\label{rem:steps}
(i) At each dyadic $\tau=p2^{-k}\in(0,1)$ in lowest terms, the azimuthal trajectory satisfies \eqref{eq:main} with $\tau$ in place of $\tau_k$. Indeed, the $k$th sine gives $(-1)^{(p-1)/2}(-1)^n$, all higher harmonics vanish, and the finitely many lower frequencies $\pi p2^{j-k}$ avoid $\pi$ modulo $2\pi$. Lemma~\ref{lem:harmonic} bounds their contribution for this fixed $\tau$. Theorem~\ref{thm:D}(3) gives a common small-step threshold for uniqueness among all trajectories.

(ii) If $\sum_k k^2a_k<\infty$, the azimuthal trajectory is bounded in $V$ for almost every $\tau\in(0,1)$. By Lemma~\ref{lem:harmonic} the $k$th contribution is bounded by $2a_k\norm g/(\nu\sqrt{\lambda_1}\,|\cos(2^{k-1}\pi\tau)|)$. The set where the cosine has modulus below $k^{-2}$ has measure $(2/\pi)\arcsin(k^{-2})\leq k^{-2}$. By Borel-Cantelli, for almost every non-dyadic $\tau$ the tail is bounded by a constant times $\sum_k k^2a_k$. Hence, the set of steps for which the azimuthal trajectory is unbounded in $V$ is dense and of measure zero for $a_k=2^{-k^2}$.
\end{remark}
\begin{lemma}[Alternating means of smooth forcing]\label{lem:means}
Let $f\in C^m_b\left([0,\infty);H\right)$ for some integer $m\geq0$ and let $f_n=f\left((n+\tfrac12)\tau\right)$. Then
\[
\limsup_{N\to\infty}\Big\|\frac1N\sum_{n=0}^{N-1}(-1)^nf_n\Big\|\leq\left(\frac\tau2\right)^m\sup_{t\geq0}\norm{f^{(m)}(t)} .
\]
\end{lemma}
\begin{proof}
For a bounded sequence $(y_n)$ in $H$ let $M_N(y)=N^{-1}\sum_{n=0}^{N-1}(-1)^ny_n$ and $\Delta y_n=y_{n+1}-y_n$. A shift of the summation index gives the following elementary identity, similar to summation by parts
\[
2\sum_{n=0}^{N-1}(-1)^ny_n=y_0-(-1)^Ny_N-\sum_{n=0}^{N-1}(-1)^n\Delta y_n ,
\]
and therefore $M_N(y)=-\frac12M_N(\Delta y)+O\left(N^{-1}\sup_n\norm{y_n}\right)$. Iterating this relation $m$ times and using $\sup_n\norm{\Delta^ky_n}\leq2^k\sup_n\norm{y_n}$ we obtain $M_N(f)=(-\frac12)^mM_N(\Delta^mf)+O(N^{-1})$. Finally, $\norm{\Delta^mf_n}\leq\tau^m\sup_t\norm{f^{(m)}(t)}$ by the integral representation of finite differences, which concludes the proof.
\end{proof}
\begin{remark}[Size of the effect]\label{rem:size}
Let $b_k>0$ and $\sum_kb_k<\infty$. Taking $a_k=2^{-mk}b_k$ gives a $C_b^m$ force with alternating mean $b_k\tau_k^m g$. For example, $b_k=k^{-2}$ shows that the exponent $m$ in Lemma~\ref{lem:means} cannot be replaced by $m+\varepsilon$ for any $\varepsilon>0$. On the other hand, the effect may be quite small. For $a_k=2^{-k^2}$, $\nu=1$ and $\tau=1/8$ the gradient norms of the alternating part and of the sum of the remaining terms at $n=10^5$ are $0.0105$ and $0.0601$, respectively, when $20\,000$ modes are used.
\end{remark}

\section{Stability of the stage values}\label{sec:stages}

\subsection{The stages solve the trapezoidal rule}\label{sec:trapezoid}
In our example the gradients at the time nodes become arbitrarily large, whereas their arithmetic means remain bounded. Let us derive the equation satisfied by these means. The resulting rule is a case of the correspondence between one-leg and multistep methods \cite{Dah76,HW2}.
\begin{proposition}[Stage recursion]\label{prop:trapezoid}
Let $(u^n)_{n\geq0}\subset V$ be a trajectory of the Navier-Stokes scheme \eqref{eq:scheme} with $\theta=1/2$ and stages $w^n\in\D(A)$. Then
\begin{equation}\label{eq:halfstep}
\frac{w^0-u^0}{\tau/2}+\nu Aw^0+B(w^0,w^0)=f_0,
\end{equation}
and, for $n\geq1$,
\begin{equation}\label{eq:trapezoid}
\frac{w^n-w^{n-1}}{\tau}+\frac\nu2A\left(w^n+w^{n-1}\right)+\frac12\big[B(w^n,w^n)+B(w^{n-1},w^{n-1})\big]=\frac{f_n+f_{n-1}}{2}.
\end{equation}
Conversely, if $u^0\in V$ and $(w^n)_{n\geq0}\subset\D(A)$ satisfies \eqref{eq:halfstep} and \eqref{eq:trapezoid}, then $u^{n+1}=2w^n-u^n$ defines a trajectory of the midpoint scheme with the stages $w^n$.
\end{proposition}
\begin{proof}
Let $r_n=(u^{n+1}-u^n)/\tau+\nu Aw^n+B(w^n,w^n)-f_n$. The half-step equation is $r_0=0$ because $u^1-u^0=2(w^0-u^0)$. Now, add two consecutive residuals. The identity $u^{n+1}-u^{n-1}=2(w^n-w^{n-1})$ shows that \eqref{eq:trapezoid} is precisely $r_n+r_{n-1}=0$. This gives the forward implication. Conversely, after reconstructing the endpoints, $r_0=0$ and $r_n=-r_{n-1}$ give $r_n=0$ at every step.
\end{proof}
Note that on the sequence $\e^{i\omega n}$ averaging multiplies each term by $\e^{-i\omega/2}\cos(\omega/2)$. In particular, if $f_n=(-1)^ng$, only the initial half step receives a force. Therefore, for the Stokes flow from rest, this gives $w^n=R^nw^0$ with $w^0=\tau(2+\nu\tau A)^{-1}g$.

\subsection{Linear stage estimates}\label{sec:stage-linear}
We return to the linear problem and allow any positive self-adjoint $A$ with $A\geq\lambda_1>0$. For $s>0$ we use $\D(A^{-s})$ to denote the completion of $H$ with respect to $\norm{A^{-s}\cdot}$, i.e., the dual of $\D(A^s)$ with pivot space $H$. In particular, $\D(A^{-1/2})=V'$. The following formulas make the difference between the two velocities explicit.
\begin{lemma}[Representation]\label{lem:ext-rep}
Let $u^0\in H$ and $(f_m)\subset\D(A^{-1/2})$, and let $R=(2-\nu\tau A)(2+\nu\tau A)^{-1}$. Then the solution of \eqref{eq:ext-lin}, understood in $V^\prime$, satisfies
\begin{align}
u^n&=R^nu^0+\sum_{i=0}^{n-1}\frac{2\tau}{2+\nu\tau A}\,R^{i}f_{n-1-i},\label{eq:ext-repu}\\
w^n&=\frac{2}{2+\nu\tau A}\,R^nu^0+\frac{\tau}{2+\nu\tau A}\,f_n+\sum_{i=1}^{n}\frac{4\tau}{(2+\nu\tau A)^2}\,R^{i-1}f_{n-i}.\label{eq:ext-repw}
\end{align}
\end{lemma}
\begin{proof}
By \eqref{eq:resolvent}, $w^n=\frac{2}{2+\nu\tau A}(u^n+\frac\tau2f_n)$ and $u^{n+1}=2w^n-u^n=Ru^n+\frac{2\tau}{2+\nu\tau A}f_n$. Induction gives \eqref{eq:ext-repu}, and inserting it into the formula for $w^n$ gives \eqref{eq:ext-repw}.
\end{proof}
The earlier force samples in \eqref{eq:ext-repw} come with one more factor of $(2+\nu\tau A)^{-1}$ than in \eqref{eq:ext-repu}. This factor is small for the modes whose amplification factors are close to $-1$. We will see that it makes their contributions summable in time.
\begin{theorem}[Stage estimates]\label{thm:ext-stage}
Let $0\leq s<1$ and $\nu,\tau>0$, and define
\[
C_s^{(1)}=1+2^s+4^{s-1}+4\left(\frac{2-s}{4\e}\right)^{2-s}\zeta(2-s),\quad
C_s^{(2)}=2^{1-s}\left(\frac{2s}{\e}\right)^{s}\Gamma(1-s),
\]
where $\zeta$ is the Riemann zeta function and we use the convention $0^0=1$.
\begin{enumerate}
\item (Forced problem) If $u^0=0$ and $(f_m)\subset H$, then for all $n\geq0$
\begin{equation}\label{eq:ext-stage}
\norm{A^sw^n}\leq\left(C_s^{(1)}\,\tau^{1-s}\nu^{-s}+C_s^{(2)}\,\nu^{-1}\lambda_1^{s-1}\right)\max_{m\leq n}\norm{f_m}.
\end{equation}
\item (Smoothing) If $f_m=0$ for all $m$ and $u^0\in H$, then for all $n\geq1$
\begin{equation}\label{eq:ext-smooth}
\norm{A^sw^n}\leq(\nu\tau)^{-s}\max\Big\{\left(\frac{s}{\e n}\right)^{s},\;2\left(\frac{1-s}{4\e n}\right)^{1-s}\Big\}\norm{u^0},
\end{equation}
and in particular $\norm{w^n}_V\leq(2\e\,\nu t_n)^{-1/2}\norm{u^0}$. Moreover, $\norm{A^sw^n}\leq\norm{A^su^0}$ if $u^0\in\D(A^s)$.
\end{enumerate}
\end{theorem}
\begin{proof}
Throughout the proof we write $z=\nu\tau\lambda$, so that $\lambda^s=(\nu\tau)^{-s}z^s$, and we recall that $\abs{R(z)}=\abs{q(z)}$.

(2) By \eqref{eq:ext-repw} and the spectral theorem, $\norm{A^sw^n}\leq(\nu\tau)^{-s}\sup_{z>0}\frac{2z^s}{2+z}\abs{q(z)}^n\norm{u^0}$. For $z\leq2$, by \eqref{eq:ext-qsmall}, $\frac{2z^s}{2+z}\abs{q}^n\leq z^s\e^{-nz}\leq(s/(\e n))^s$. For $z\geq2$, in turn, \eqref{eq:ext-qlarge} gives
\[
\frac{2z^s}{2+z}\abs{q}^n\leq2(z+2)^{s-1}\e^{-4n/(z+2)}\leq2\sup_{y>0}y^{s-1}\e^{-4n/y}=2\left(\frac{1-s}{4\e n}\right)^{1-s}.
\]
For $s=1/2$ both terms equal $(2\e n)^{-1/2}$ and the last assertion follows from $\frac{2}{2+z}\abs{q(z)}^n\leq1$.

(1) Set $F_n=\max_{m\leq n}\norm{f_m}$. In the sum of previous samples we use separate bounds for $z\leq2$ and $z\geq2$, since $|q(z)|$ can approach one at either end of the positive axis. By \eqref{eq:ext-repw} and the spectral theorem,
\[
\norm{A^sw^n}\leq\tau^{1-s}\nu^{-s}\left(\sup_{z>0}\frac{z^s}{2+z}+\sum_{m\geq0}\left(H_m+L_m\right)\right)F_n,
\]
where, with $z_1=\nu\tau\lambda_1$,
\[
H_m=\sup_{z\geq2}\frac{4z^s}{(2+z)^2}\abs{q(z)}^m,\quad L_m=\sup_{z_1\leq z\leq2}\frac{4z^s}{(2+z)^2}\abs{q(z)}^m,
\]
and $L_m=0$ if $z_1>2$. We estimate the three contributions separately. First, $z^s\leq1+z$ gives $\sup_{z>0} z^s/(2+z)\leq1$. Next, by \eqref{eq:ext-qlarge} and $z^s\leq(z+2)^s$ we have $H_m\leq4\sup_{y\geq4}y^{s-2}\e^{-4m/y}$. Thus $H_0\leq4^{s-1}$ and for $m\geq1$, $H_m\leq4\left(\frac{2-s}{4\e m}\right)^{2-s}$, so that
\[
\sum_{m\geq0}H_m\leq4^{s-1}+4\left(\frac{2-s}{4\e}\right)^{2-s}\zeta(2-s).
\]
Finally, by \eqref{eq:ext-qsmall} and $(2+z)^2\geq4$, $L_m\leq\sup_{z_1\leq z\leq2}z^s\e^{-mz}$. Therefore, $L_0\leq2^s$ and, for $m\geq1$, using $x^s\e^{-x}\leq(2s/\e)^s\e^{-x/2}$ with $x=mz\geq mz_1$,
\[
L_m\leq\left(\frac{2s}{\e}\right)^sm^{-s}\e^{-mz_1/2},\quad
\sum_{m\geq1}m^{-s}\e^{-mz_1/2}\leq\int_0^\infty x^{-s}\e^{-xz_1/2}\diff x=\Gamma(1-s)\left(\frac{2}{z_1}\right)^{1-s}.
\]
Since $\tau^{1-s}\nu^{-s}z_1^{s-1}=\nu^{-1}\lambda_1^{s-1}$, collecting the terms gives \eqref{eq:ext-stage}.
\end{proof}
\begin{remark}\label{rem:ext-stage}
(i) The first term in \eqref{eq:ext-repu} shows why we needed to take averages to obtain smoothing. Indeed, for unbounded $A$, $s>0$ and any $n$,
\[
\sup_{u^0\in\D(A^s),\,\norm{u^0}=1}\norm{A^sR^nu^0}=\sup_{\lambda\in\sigma(A)}\lambda^s\abs{q(\nu\tau\lambda)}^n=\infty .
\]
For the forced problem with an unbounded spectrum, we can take $g\in H\setminus V$ in Proposition~\ref{prop:ext-scale}. Under the additional spectral hypothesis of Theorem~\ref{thm:ext-sharp} we also know the best asymptotic constant. In the single-mode example used there, the stages have norm at most $(\tau/(8\nu))^{1/2}$ by \eqref{eq:stagemode}, while the endpoint at the prescribed horizon satisfies $\norm{u^n}_V\geq\psi(x_n)(t_n/\nu)^{1/2}$. Theorem~\ref{thm:main} shows the same separation for one fixed smooth force.

(ii) For $s=1/2$ the constant in \eqref{eq:ext-smooth} is that of the continuous semigroup, since
\[
 \sup_{\lambda>0}\lambda^{1/2}\e^{-\nu\lambda t}=(2\e\nu t)^{-1/2}.
\]
For $s>1/2$, on the other hand, the decay $n^{-(1-s)}$ in \eqref{eq:ext-smooth} is slower than the parabolic rate $n^{-s}$.

(iii) Averaging to reduce oscillations in the trapezoidal rule goes back to \cite{Lin71}. The procedure in \cite{Os03} averages consecutive stages to reduce the effect of nonsmooth initial data. Here, the stage estimate shows what averaging can do in the presence of a persistent force.
\end{remark}

\subsection{The trapezoidal rule with averaged forcing}\label{sec:trapcor}
We can use the stage estimate for a trapezoidal computation started from any $v^0\in V$.
\begin{corollary}[Trapezoidal rule with averaged forcing]\label{cor:trapezoid}
Let $A$ be as in Section~\ref{sec:stage-linear}, $\nu,\tau>0$ and $v^0\in V$, and let $(g_n)_{n\geq0}\subset H$ be a bounded sequence. Then we find the solution of the linear trapezoidal scheme
\[
\frac{v^n-v^{n-1}}{\tau}+\frac\nu2A\left(v^n+v^{n-1}\right)=\frac{g_n+g_{n-1}}{2},\quad n\geq1,
\]
satisfies, for all $n\geq0$,
\[
\norm{v^n}_V\leq\norm{v^0}_V+\left(\left(C^{(1)}_{1/2}+8^{-1/2}\right)\sqrt{\frac\tau\nu}+\frac{C^{(2)}_{1/2}}{\nu\sqrt{\lambda_1}}\right)\sup_{m}\norm{g_m},
\]
with the constants of Theorem~\ref{thm:ext-stage}.
\end{corollary}
\begin{proof}
The recursion reads $v^n=Rv^{n-1}+\tau(2+\nu\tau A)^{-1}(g_n+g_{n-1})$. Solving it and using the identity $R^i+R^{i-1}=4(2+\nu\tau A)^{-1}R^{i-1}$ we obtain
\[
v^n=R^nv^0-\frac{\tau}{2+\nu\tau A}\,R^ng_0+\frac{\tau}{2+\nu\tau A}\,g_n+\sum_{i=1}^{n}\frac{4\tau}{(2+\nu\tau A)^2}\,R^{i-1}g_{n-i}.
\]
The last two terms constitute the forced part of the stage representation \eqref{eq:ext-repw} with the samples $g_m$, and thus they are bounded in $V$ by Theorem~\ref{thm:ext-stage}(1) with $s=1/2$. Moreover, $\norm{R^nv^0}_V\leq\norm{v^0}_V$ and, since $z^{1/2}/(2+z)\leq8^{-1/2}$, the second term is bounded in $V$ by $\sqrt{\tau/(8\nu)}\,\norm{g_0}$.
\end{proof}
\begin{remark}[Midpoint or nodal forcing]\label{rem:sampling}
For a force $f(t)$ we can either average the nodal values $f(t_n)$ and $f(t_{n-1})$ or use the midpoint value $f(t_{n-1/2})$. The first choice gives the bound in Corollary~\ref{cor:trapezoid}. The second gives exactly \eqref{eq:ext-lin} in the Stokes case, so the endpoint examples of Section~\ref{sec:endpoints} apply. They also give solutions of the nonlinear trapezoidal scheme with midpoint forcing on the disk, where the convective term has zero projection.
\end{remark}

\subsection{Stage stability for small Navier-Stokes data}\label{sec:stage-ns}
We now return to the Navier-Stokes setting of Section~\ref{sec:prelim}. We shall use the embeddings $\D(A^{\vartheta})\hookrightarrow H^{2\vartheta}(\Omega)^2$, $0\leq\vartheta\leq1$, which follow by interpolation between $H\hookrightarrow L^2(\Omega)^2$ and $\D(A)\hookrightarrow H^2(\Omega)^2$ (see also \cite{FM}), and the two-dimensional Sobolev embeddings $H^{1/2}(\Omega)\hookrightarrow L^4(\Omega)$ and $H^{3/2}(\Omega)\hookrightarrow L^\infty(\Omega)$. Thus, there are constants $C_4$ and $C_\infty$, depending on $\Omega$, such that
\begin{equation}\label{eq:ext-embed}
\norm{\psi}_{L^4}\leq C_4\norm{A^{1/4}\psi},\quad\norm{\psi}_{L^\infty}\leq C_\infty\norm{A^{3/4}\psi}.
\end{equation}
For $\phi\in V'$ the condition $\phi\in\D(A^{-1/4})$ means that
\[
 \norm{A^{-1/4}\phi}=\sup_{\psi\in V,\ \norm{A^{1/4}\psi}\leq1}
             \abs{\langle\phi,\psi\rangle}<\infty .
\]
We estimate the nonlinear term in this space in order to apply Theorem~\ref{thm:ext-stage} with $s=3/4$.
\begin{lemma}\label{lem:ext-bilinear}
For $v,w\in V$ we have $B(v,w)\in\D(A^{-1/4})$ and
\[
\norm{A^{-1/4}B(v,w)}\leq C_B\norm{v}_V\norm{w}_V,\quad C_B=C_4\,C_L^{1/2}\lambda_1^{-1/4}.
\]
\end{lemma}
\begin{proof}
For $\psi\in V$, H\"older's inequality, \eqref{eq:lady}, \eqref{eq:poincare} and \eqref{eq:ext-embed} give
\[
\abs{b(v,w,\psi)}\leq\norm{v}_{L^4}\norm{\nabla w}\norm{\psi}_{L^4}\leq C_L^{1/2}\lambda_1^{-1/4}\norm{v}_V\,\norm{w}_V\,C_4\norm{A^{1/4}\psi},
\]
which is the claim.
\end{proof}
We can now include the convection in the force and solve for the stages by contraction. For a sequence $\phi=(\phi_m)$ in $\D(A^{-1/4})$, let
\begin{equation}\label{eq:ext-Kdef}
(\mathcal K\phi)^n=\frac{\tau}{2+\nu\tau A}\,\phi_n+\sum_{i=1}^{n}\frac{4\tau}{(2+\nu\tau A)^2}\,R^{i-1}\phi_{n-i}
\end{equation}
denote the forced part of \eqref{eq:ext-repw}. Since $\mathcal K$ commutes with powers of $A$, Theorem~\ref{thm:ext-stage}(1) with $s=3/4$, applied to $A^{-1/4}\phi$, gives for $\tau\leq1$
\begin{equation}\label{eq:ext-K}
\norm{(\mathcal K\phi)^n}_V\leq\mathsf K\,\max_{m\leq n}\norm{A^{-1/4}\phi_m},\quad\mathsf K=C^{(1)}_{3/4}\,\nu^{-3/4}+C^{(2)}_{3/4}\,\nu^{-1}\lambda_1^{-1/4}.
\end{equation}
\begin{proposition}[Stage stability for small data]\label{prop:ext-small}
Let $0<\tau\leq1$, $u^0\in V$ and $\sup_m\norm{f_m}\leq F$, and assume that the number $\varepsilon=\norm{u^0}_V+\mathsf K\lambda_1^{-1/4}F$ satisfies $8\,\mathsf K\,C_B\,\varepsilon\leq1$. The Navier-Stokes scheme \eqref{eq:scheme} with $\theta=1/2$ then has a trajectory with $\sup_{n\geq0}\norm{w^n}_V\leq2\varepsilon$, and it is the only trajectory with this property.
\end{proposition}
\begin{proof}
Start by writing the stage equations with $f_m-B(w^m,w^m)$ as the force. By Lemma~\ref{lem:ext-rep}, a sequence in $\D(A)$ gives stages of a trajectory from $u^0$ exactly when $w=\Phi(w)$, where
\[
\Phi(w)^n=\frac{2}{2+\nu\tau A}R^nu^0+\left(\mathcal K[f-B(w,w)]\right)^n,\quad\left(f-B(w,w)\right)_m=f_m-B(w^m,w^m).
\]
We reconstruct the endpoints by $u^{n+1}=2w^n-u^n$. The homogeneous part of $\Phi$ has $V$ norm at most $\norm{u^0}_V$, and $\norm{A^{-1/4}f_m}\leq\lambda_1^{-1/4}F$. Thus, \eqref{eq:ext-K} and Lemma~\ref{lem:ext-bilinear} bound $\Phi$ to the closed ball in $\ell^\infty(\mathbb N_0;V)$ given by $\sup_n\norm{w^n}_V\leq2\varepsilon$ by $\varepsilon+4\mathsf KC_B\varepsilon^2\leq3\varepsilon/2$. Expanding the difference of the two quadratic terms gives a Lipschitz constant $4\mathsf KC_B\varepsilon\leq1/2$. The fixed point belongs to $\D(A^{3/4})$ at each step by the resolvent formula. By \eqref{eq:ext-embed} its convection is in $H$. Applying \eqref{eq:resolvent} again shows that each stage belongs to $\D(A)$. Uniqueness in the ball follows from contraction.
\end{proof}
The disk forcing of Theorem~\ref{thm:B} can be scaled to arbitrarily small amplitude while retaining endpoint growth.

\section{Stabilization}\label{sec:stab}

\subsection{The optimal exponent for the Stokes problem}\label{sec:linear}
Let $B=0$ and $1/2<\theta<1$. Testing the scheme with $2\tau Aw^n$, using \eqref{eq:identity} and Young's inequality, we obtain with $Y_n=\norm{u^n}_V^2$
\begin{equation}\label{eq:linearE}
Y_{n+1}-Y_n+2\delta\norm{d^n}_V^2+\nu\tau\norm{Aw^n}^2\leq\tau F^2/\nu .
\end{equation}
The term with $\delta$ controls the difference between the endpoint and the stage. Indeed, $u^{n+1}=w^n+(1-\theta)d^n$, so
\begin{equation}\label{eq:endpoint}
Y_{n+1}\leq2\norm{w^n}_V^2+2(1-\theta)^2\norm{d^n}_V^2 .
\end{equation}
Let $\kappa=\min\{\nu\lambda_1/2,\,\delta/[\tau(1-\theta)^2]\}$. Combining \eqref{eq:linearE} with \eqref{eq:endpoint} and \eqref{eq:poincare} we arrive at $(1+\kappa\tau)Y_{n+1}\leq Y_n+\tau F^2/\nu$, and hence
\begin{equation}\label{eq:linearsol}
Y_n\leq(1+\kappa\tau)^{-n}Y_0+\frac{F^2}{\nu\kappa}\big[1-(1+\kappa\tau)^{-n}\big].
\end{equation}
If $\delta=c\tau^\alpha$ with $0<\alpha\leq1$, then $\delta/\tau$ stays bounded away from zero as $\tau\downarrow0$. Thus \eqref{eq:linearsol} gives a uniform bound. To see how small $\delta$ can be, we return to an alternating force in a single mode.
\begin{theorem}[Sharpness of the exponent]\label{thm:sharp}
Consider the Stokes problem on the unit disk and $\delta=c\tau^\alpha$ with $c>0$ and $\alpha>0$. A long-time $V$ estimate that is uniform in all sufficiently small $\tau$ over all forcing sequences with $\sup_n\norm{f_n}\leq F$, for a fixed $F>0$, holds if and only if $\alpha\leq1$. On the other hand, second-order consistency for the general smooth ODE test problem requires $\alpha\geq1$. Therefore, $\alpha=1$ is the unique exponent in this power-law class that meets both conditions.
\end{theorem}
\begin{proof}
Sufficiency follows from \eqref{eq:linearsol}. For necessity, it suffices to take $u^0=0$, since the homogeneous solution has the $V$ norm at most $\norm{u^0}_V$. Observe also that by linearity, we may set $F=1$. Choose a normalized azimuthal eigenfunction $\phi_j$ and put $f_n=(-1)^n\phi_j$. The homogeneous scalar amplification factor equals
\[
R_\theta(z)=\frac{1-(1-\theta)z}{1+\theta z},\quad z=\nu\tau\lambda_j,
\]
and has a modulus strictly less than one for finite positive $z$. Writing the limiting two-cycle as $u^n=(-1)^{n-1}b\phi_j$ we obtain $2b/\tau+2\delta\nu\lambda_j b=1$. The corresponding $V$ norm is
\[
G(\lambda_j)=\frac{\tau\sqrt{\lambda_j}}{2(1+\delta\nu\tau\lambda_j)}.
\]
The largest value of $G(\lambda)$ for $\lambda>0$ occurs at $\lambda_*=(\delta\nu\tau)^{-1}$ and equals $(4\sqrt\nu)^{-1}\sqrt{\tau/\delta}$. By \eqref{eq:bessel} there are eigenvalues with $\lambda_j/\lambda_*\to1$ as $\tau\downarrow0$. Their response is therefore asymptotic to $(4\sqrt{c\nu})^{-1}\tau^{(1-\alpha)/2}$ and diverges when $\alpha>1$. The force can depend on $\tau$ here because the estimate is required for every unit-bounded sequence. For example, $\cos(\pi(t/\tau-\theta))\phi_j$ has the required samples at $t_n+\theta\tau$.

As for consistency, an expansion for the scalar decay test equation gives
\[
R_\theta(z)-\e^{-z}=\delta z^2+\left(\tfrac16-\theta^2\right)z^3+O(z^4).
\]
Since $z$ is proportional to $\tau$ in this test, the quadratic term is of order $2+\alpha$. For $\alpha<1$ it dominates the cubic term, ruling out a local error of order three. For $\alpha\geq1$ a Taylor expansion of the one-leg formula gives local error $O(\tau^3)$ for smooth ODEs.
\end{proof}
\begin{remark}\label{rem:sharp-domains}
For the linear problem, the proof of necessity uses the disk only through the existence of eigenvalues satisfying $\lambda_j/\lambda_*\to1$. By Remark~\ref{rem:ext-sharp}(i), Theorem~\ref{thm:sharp} therefore holds on every bounded smooth domain in the plane. For each admissible $\delta>0$ the response to an alternating force in a single mode approaches a two-cycle. Its limiting $V$ norm, maximized over the continuous parameter $\lambda>0$, is $(4\sqrt\nu)^{-1}\sqrt{\tau/\delta}$.
\end{remark}
\begin{remark}[Autonomous Stokes forcing]\label{rem:autonomous}
At the exact midpoint, a constant forcing $g\in H$ does not cause instability of this kind. Indeed, subtracting $u_*=\nu^{-1}A^{-1}g\in\D(A)$ reduces the problem to a homogeneous scheme whose spectral propagator is contractive in $V$, and thus $\norm{u^n}_V\leq\norm{u^0-u_*}_V+\norm{u_*}_V$ for every step. However, this argument does not extend to the nonlinear problem with autonomous forcing.
\end{remark}

\subsection{An energy associated with the stage}\label{sec:large}
Let us now return to the Navier-Stokes equations. We would like to estimate $\norm{w^n}_V$ for all $\theta\in[1/2,1]$ in such a way that we can also put $\theta=1/2$ in the resulting bound. Throughout the proof $\theta$ is fixed during the calculation, although it may depend on $\tau$. We write
\[
 X_n=\norm{u^n}^2,\quad Y_n=\norm{u^n}_V^2,\quad Z_n=\norm{w^n}_V^2,\quad
 b_0=\frac{F^2}{\nu\lambda_1},\quad b_1=\frac{2F^2}{\nu}.
\]
Testing \eqref{eq:scheme} first with $2\tau w^n$ and then with $2\tau Aw^n$ we obtain
\begin{align}
X_{n+1}-X_n+2\delta\norm{d^n}^2+\nu\tau Z_n&\leq\tau b_0,\label{eq:Henergy}\\
Y_{n+1}-Y_n+2\delta\norm{d^n}_V^2+\nu\tau\norm{Aw^n}^2&\leq\tau b_1+\tau K_\nu\norm{w^n}^2Z_n^2 .\label{eq:Venergy}
\end{align}
Indeed, in the first case the trilinear form vanishes and we use \eqref{eq:poincare} to estimate the force. In the second one, we use \eqref{eq:young} and $2\abs{\ip{f_n}{Aw^n}}\leq(\nu/2)\norm{Aw^n}^2+b_1$. The differences on the left follow from \eqref{eq:identity}.

For the implicit Euler method $Z_n=Y_{n+1}$ and a bound for the sum of $\tau Z_n$ on intervals of a fixed length is useful in applying the uniform Gr\"onwall lemma \cite{TW06}. At the midpoint two large consecutive velocities may have a small arithmetic mean. Moreover, a bound for $Y_n$ is precisely what fails in Theorem~\ref{thm:B}. What quantity can we estimate instead?

The equation for the stage suggests an answer. Put
\[
 a=\theta\nu\tau,\quad S=(I+aA)^{-1},\quad g_n=f_n-B(w^n,w^n).
\]
Since $w^n-u^n=\theta d^n$, we have
\begin{equation}\label{eq:stagerep}
 w^n=Su^n+\theta\tau Sg_n .
\end{equation}
We shall first show that the last term is small in $V$ whenever the stage is bounded in this space. This suggests considering
\begin{equation}\label{eq:Pi}
 \Pi_n=\norm{Su^n}_V^2 .
\end{equation}
Notice that $\Pi_n$ can be calculated before solving for $w^n$. We shall use this fact in the construction of the solution.

For $0<s<1$ the maximum of $x^s/(1+x)$ occurs at $x=s/(1-s)$. Taking $x=a\lambda$ in the spectral representation of $S$ gives
\begin{equation}\label{eq:Sprop}
 \norm{S}\leq1,\quad aAS=I-S,\quad
 \norm{A^{1/2}S}\leq\frac1{2a^{1/2}},\quad
 \norm{A^{3/4}S}\leq\frac{3^{3/4}}{4a^{3/4}},\quad \norm{AS}\leq\frac1a ,
\end{equation}
where the norms are operator norms on $H$. For $R>0$ put
\begin{equation}\label{eq:xi}
 \xi(\tau,R)=\frac12\sqrt{\frac\tau\nu}\,F+\beta\tau^{1/4}R^2,
 \quad \beta=\frac{3^{3/4}C_B}{4\nu^{3/4}} .
\end{equation}
\begin{lemma}[Construction of a stage]\label{lem:stage-energy}
Suppose $u^n\in V$ and $\norm{f_n}\leq F$. Any stage with $\norm{w^n}_V\leq R$ satisfies
\begin{equation}\label{eq:equiv}
 \norm{w^n-Su^n}_V\leq \xi(\tau,R).
\end{equation}
Conversely, suppose $R\geq4$ and
\[
 \sqrt{\Pi_n}\leq R-1,\quad \xi(\tau,R)\leq1,\quad \tau C_L^2R^2\leq\nu .
\]
Then there exists a stage $w^n\in\D(A)$ with $\norm{w^n}_V\leq R$ and it is the only stage solution in $V$.
\end{lemma}
\begin{proof}
By \eqref{eq:Sprop}, $\theta\tau\norm{Sf_n}_V\leq\frac12\sqrt{\theta\tau/\nu}\,F$. To deal with convection, we use the Lemma~\ref{lem:ext-bilinear}. For $v,w\in V$ we have
\begin{equation}\label{eq:SB}
\begin{aligned}
 \theta\tau\norm{SB(v,w)}_V
 &\leq\theta\tau\norm{A^{3/4}S}\,\norm{A^{-1/4}B(v,w)}\\
 &\leq\beta(\theta\tau)^{1/4}\norm v_V\norm w_V .
\end{aligned}
\end{equation}
This proves \eqref{eq:equiv}. Let us now consider the mapping $T(w)=S(u^n+\theta\tau f_n)-\theta\tau SB(w,w)$. The preceding estimates give $\norm{T(w)}_V\leq R-1+\xi(\tau,R)\leq R$ on the closed ball of radius $R$ in $V$. Since $B(w,w)-B(v,v)=B(w,w-v)+B(w-v,v)$, its Lipschitz constant there is at most $2\beta\tau^{1/4}R\leq2/R\leq1/2$.

The fixed point belongs to $\D(A^{3/4})$, since $S$ maps $\D(A^{-1/4})$ into this space. By \eqref{eq:ext-embed} the fixed point is bounded in $L^\infty(\Omega)^2$, whence its convection belongs to $H$. Another application of \eqref{eq:stagerep} gives $w^n\in\D(A)$. Finally, $1/(\theta\tau)\geq C_L^2R^2/\nu$, so Lemma~\ref{lem:unique} gives uniqueness also outside the ball.
\end{proof}

In order to derive an estimate for $\Pi_n$ we shall test \eqref{eq:scheme} with $2\tau S^2Aw^n$. Let us see how to estimate the resulting nonlinear term. We shall need the inequality
\begin{equation}\label{eq:tri}
\abs{b(v,w,\phi)}\leq C_\Omega\norm{v}^{1/2}\norm{v}_V^{1/2}\,\norm{w}_V^{1/2}\norm{Aw}^{1/2}\,\norm{\phi},\quad v\in V,\ w\in\D(A),\ \phi\in H .
\end{equation}
It follows from H\"older's inequality with exponents $(4,4,2)$, \eqref{eq:lady} and the estimate for $\norm{\nabla w}_{L^4}$ used in \eqref{eq:conv}. Enlarging $K_\nu$ in \eqref{eq:young}, if necessary, we may assume that
\begin{equation}\label{eq:Kscalar}
 2C_\Omega xy^{3/2}\leq\frac\nu2y^2+K_\nu x^4,\quad x,y\geq0 .
\end{equation}

\begin{lemma}[Trilinear form and the resolvent]\label{lem:trilinear}
Let $w\in\D(A)$ and $\phi=SAw$. Then
\begin{equation}\label{eq:tri-identity}
b(w,w,\phi)=b(w,Sw,\phi),\quad b(w,w,S\phi)=b(w,Sw,S\phi)-a\,b(w,S\phi,\phi).
\end{equation}
Consequently,
\begin{equation}\label{eq:trilinear}
2\abs{b(w,w,S^2Aw)}\leq\left(\frac\nu2+\sqrt2\,C_\Omega\,a^{1/4}\norm{w}^{1/2}\norm{w}_V^{1/2}\right)\norm{SAw}^2+K_\nu\norm{w}^2\norm{w}_V^2\norm{Sw}_V^2 .
\end{equation}
\end{lemma}
\begin{proof}
By \eqref{eq:Sprop}, $w=Sw+a\phi$. We use this equality in the second argument of $b(w,w,\psi)$. When $\psi=\phi$, the added term vanishes due to skew symmetry. When $\psi=S\phi$, it becomes $-a\,b(w,S\phi,\phi)$. Here $\phi=(w-Sw)/a\in V$, so both applications of skew symmetry are justified. This proves \eqref{eq:tri-identity}. To estimate $b(w,Sw,S\phi)$ we use \eqref{eq:tri} with $ASw=\phi$ and $\norm{S\phi}\leq\norm\phi$, and then apply \eqref{eq:Kscalar}. This gives
\[
2\abs{b(w,Sw,S\phi)}\leq2C_\Omega\left(\norm{w}^{1/2}\norm{w}_V^{1/2}\norm{Sw}_V^{1/2}\right)\norm{\phi}^{3/2}\leq\frac\nu2\norm\phi^2+K_\nu\norm{w}^2\norm{w}_V^2\norm{Sw}_V^2 .
\]
Furthermore, by \eqref{eq:tri} and \eqref{eq:Sprop},
\[
a\abs{b(w,S\phi,\phi)}\leq a\,C_\Omega\norm{w}^{1/2}\norm{w}_V^{1/2}\,\norm{A^{1/2}S\phi}^{1/2}\norm{AS\phi}^{1/2}\,\norm\phi\leq\frac{C_\Omega}{\sqrt2}\,a^{1/4}\norm{w}^{1/2}\norm{w}_V^{1/2}\norm\phi^2 ,
\]
since $a\,(2a^{1/2})^{-1/2}a^{-1/2}=a^{1/4}/\sqrt2$. By doubling the second estimate and adding it to the first, we obtain \eqref{eq:trilinear}.
\end{proof}
\begin{lemma}[An estimate of the weighted endpoint energy]\label{lem:Pi-energy}
Let $u^n,u^{n+1}$ be two consecutive values of a trajectory of \eqref{eq:scheme} with the stage $w^n\in\D(A)$, and suppose that
\begin{equation}\label{eq:smallness}
\sqrt2\,C_\Omega\,(\nu\tau)^{1/4}\norm{w^n}^{1/2}\norm{w^n}_V^{1/2}\leq\frac\nu4 .
\end{equation}
Then
\begin{equation}\label{eq:Pi-energy}
\Pi_{n+1}-\Pi_n+2\delta\norm{Sd^n}_V^2+\nu\tau\norm{SAw^n}^2\leq2\tau b_1+\tau K_\nu\norm{w^n}^2\,Z_n\,\norm{Sw^n}_V^2 .
\end{equation}
\end{lemma}
\begin{proof}
We apply \eqref{eq:identity} in $V$ to $Su^n$ and $Su^{n+1}$. Since $\ip{Sd^n}{Sw^n}_V=\ip{d^n}{S^2Aw^n}$, testing \eqref{eq:scheme} with $2\tau S^2Aw^n$ gives
\[
\Pi_{n+1}-\Pi_n+2\delta\norm{Sd^n}_V^2+2\nu\tau\norm{SAw^n}^2=2\tau\ip{f_n}{S^2Aw^n}-2\tau\,b(w^n,w^n,S^2Aw^n).
\]
The forcing term is bounded by $2\tau F\norm{SAw^n}\leq\tau(\nu/4)\norm{SAw^n}^2+4\tau F^2/\nu$. For the nonlinear term we use \eqref{eq:trilinear}, in which $a\leq\nu\tau$ and, by \eqref{eq:smallness}, the coefficient of $\norm{SAw^n}^2$ does not exceed $3\nu/4$. This gives \eqref{eq:Pi-energy}.
\end{proof}

\subsection{A stage estimate uniform with respect to the parameter}\label{sec:midpoint-stage}
There are two different factors in the last term of \eqref{eq:Pi-energy}. By \eqref{eq:equiv} we can estimate $Z_n$ in terms of $\Pi_n$. Hence, to use the discrete Gr\"onwall inequality, we would like to bound $\norm{w^n}$ and the sum of $\tau\norm{Sw^n}_V^2$ over a time interval of fixed length. We shall obtain both estimates from the equation satisfied by two consecutive stages.

For $n\geq1$ let
\[
 e^n=w^n-w^{n-1},\quad m^n=\theta w^n+(1-\theta)w^{n-1},
 \quad \bar g_n=\theta g_n+(1-\theta)g_{n-1}
\]
and define $\bar f_n$ in the same way. Since $e^n=\theta d^n+(1-\theta)d^{n-1}$, multiplying two consecutive equations in \eqref{eq:scheme} by $\theta$ and $1-\theta$, respectively, gives
\begin{equation}\label{eq:trap-m}
 \frac{e^n}{\tau}+\nu Am^n=\bar g_n .
\end{equation}
Note that for $\theta=1/2$ this is precisely \eqref{eq:trapezoid}. and we can ask what happens to the convective term when we test it with $m^n$?

\begin{lemma}[Energy of two consecutive stages]\label{lem:stage-L2}
For a trajectory of \eqref{eq:scheme} and $n\geq1$ we have
\begin{equation}\label{eq:stage-L2}
\begin{aligned}
 \norm{w^n}^2-\norm{w^{n-1}}^2+2\delta\norm{e^n}^2+2\nu\tau\norm{m^n}_V^2
 ={}&2\tau\ip{\bar f_n}{m^n}\\
 &+2\tau\theta(1-\theta)b(e^n,w^n,e^n).
\end{aligned}
\end{equation}
If both stages have $V$ norm at most $R$ and $\sup_j\norm{f_j}\leq F$, then
\begin{equation}\label{eq:e-small}
 \norm{m^n-Sw^{n-1}}_V\leq\xi(\tau,R),\quad
 \norm{e^n}\leq\eta(\tau,R):=\sqrt{\frac{\nu\tau}{2}}R+
            \frac{2\xi(\tau,R)}{\sqrt{\lambda_1}} .
\end{equation}
\end{lemma}
\begin{proof}
Write $w^n=m^n+(1-\theta)e^n$ and $w^{n-1}=m^n-\theta e^n$. In the weighted sum of the two nonlinear terms the mixed products cancel, whereas the coefficient of $B(e^n,e^n)$ is $\theta(1-\theta)^2+(1-\theta)\theta^2=\theta(1-\theta)$. Hence
\[
 \bar g_n=\bar f_n-B(m^n,m^n)-\theta(1-\theta)B(e^n,e^n).
\]
Since $b(m^n,m^n,m^n)=0$ and
\[
 b(e^n,e^n,m^n)=-b(e^n,m^n,e^n)=-b(e^n,w^n,e^n),
\]
testing with $2\tau m^n$ and applying \eqref{eq:identity} to the two stages gives \eqref{eq:stage-L2}.

Now $m^n=w^{n-1}+\theta e^n$, so that \eqref{eq:trap-m} gives
\[
 m^n=Sw^{n-1}+\theta\tau S\bar g_n,\quad
 e^n=-\nu\tau ASw^{n-1}+\tau S\bar g_n .
\]
Apply \eqref{eq:SB} to each convective term in the original definition of $\bar g_n$. By convexity $\theta\tau\norm{S\bar g_n}_V\leq\xi(\tau,R)$. Consequently, by \eqref{eq:Sprop} and \eqref{eq:poincare},
\[
 \norm{e^n}\leq\frac{\nu\tau}{2\sqrt a}\norm{w^{n-1}}_V+
 \frac{\xi(\tau,R)}{\theta\sqrt{\lambda_1}} .
\]
Using $a=\theta\nu\tau$ and $\theta\geq1/2$ we obtain \eqref{eq:e-small}.
\end{proof}

A bound for the sum of $\tau\norm{Sw^n}_V^2$ allows us to find an index $i$ for which $\norm{Sw^i}_V$ is small. We would like to start with the Gr\"onwall argument at this index. By \eqref{eq:equiv} we need a bound for $\norm{w^i}_V$ itself. This is immediate on the modes for which $a\lambda\leq1$, since there the eigenvalues of $S$ are at least $1/2$. For the remaining modes, we use the additional resolvent in the representation of the stage, as in Section~\ref{sec:stage-linear}.

\begin{lemma}[The higher modes]\label{lem:stiff}
Let $Q$ denote the spectral projection onto $a\lambda>1$. There is an absolute constant $D$ such that
\begin{equation}\label{eq:stiff}
 \norm{w^n}_V\leq2\norm{Sw^n}_V+\tfrac12\norm{u^0}_V+
 D\tau^{1/4}\nu^{-3/4}
 \left(\lambda_1^{-1/4}F+C_B\max_{0\leq j\leq n} Z_j\right)
\end{equation}
for every $n\geq0$ and every $\theta\in[1/2,1]$.
\end{lemma}
\begin{proof}
Put $\mathcal R=I-\nu\tau AS$. Substituting \eqref{eq:stagerep} into $u^{n+1}=u^n+(w^n-u^n)/\theta$ gives $u^{n+1}=\mathcal R u^n+\tau Sg_n$. Iterating and returning to \eqref{eq:stagerep} we find
\begin{equation}\label{eq:theta-rep}
 w^n=S\mathcal R^nu^0+\theta\tau Sg_n+
       \tau S^2\sum_{j=0}^{n-1}\mathcal R^jg_{n-1-j}.
\end{equation}
On the range of $Q$ let $y=1+\theta\nu\tau\lambda>2$. Since $1\leq1/\theta\leq2$, the multiplier of $\mathcal R$ satisfies
\[
 \frac2y-1\leq R_\theta(\nu\tau\lambda)=1-\frac{1-y^{-1}}{\theta}\leq\frac1y,
 \quad |R_\theta(\nu\tau\lambda)|\leq1-\frac1y\leq\e^{-1/y}.
\]
In particular $\norm{QS\mathcal R^nu^0}_V\leq\norm{u^0}_V/2$.

By Lemma~\ref{lem:ext-bilinear}, for $k\leq n$ we have
\[
 \norm{A^{-1/4}g_k}\leq H_n:=\lambda_1^{-1/4}F+C_B\max_{0\leq j\leq n}Z_j .
\]
Thus we need to apply $A^{3/4}$ to the two multipliers of the force in \eqref{eq:theta-rep}. Indeed, $A^{1/2}Sg_k=A^{3/4}S(A^{-1/4}g_k)$, and similarly for the sum. Since $\lambda=(y-1)/(\theta\nu\tau)$,
\[
 \frac{\theta\tau\lambda^{3/4}}{y}\leq\tau^{1/4}\nu^{-3/4},\quad
 \frac{\tau\lambda^{3/4}}{y^2}|R_\theta(\nu\tau\lambda)|^j
 \leq 2^{3/4}\tau^{1/4}\nu^{-3/4}y^{-5/4}\e^{-j/y}.
\]
For $j=0$ the last factor $y^{-5/4}\e^{-j/y}$ is at most $2^{-5/4}$. For $j\geq1$ the substitution $x=j/y$ gives the bound $j^{-5/4}\max_{x>0}x^{5/4}\e^{-x}=(5/(4\e j))^{5/4}$. The series is summable. Hence, the last two terms of \eqref{eq:theta-rep} projected onto $QH$ have combined $V$ norm at most $D\tau^{1/4}\nu^{-3/4}H_n$ with
\[
 D=1+2^{3/4}\left(2^{-5/4}+\left(\frac{5}{4\e}\right)^{5/4}\zeta(5/4)\right).
\]
Adding the estimate $\norm{(I-Q)w^n}_V\leq2\norm{Sw^n}_V$ completes the proof.
\end{proof}

We are now ready to prove the stage estimate. In particular, we have to make sure that the step size needed to construct a stage can be chosen independently of the number of steps already taken.

\begin{theorem}[Uniform stability of the stages]\label{thm:midpoint-stage}
Let $u^0\in V$ and $\sup_n\norm{f_n}\leq F<\infty$. There exist $E_0,R_0$ and $\tau_0>0$, depending only on $\nu$, $\Omega$, $F$ and the initial norms $\norm{u^0}$, $\norm{u^0}_V$, such that for every $0<\tau\leq\tau_0$ and every fixed $\theta\in[1/2,1]$ the scheme \eqref{eq:scheme} has a unique trajectory and
\[
 \sup_{n\geq0}\norm{w^n}^2\leq E_0,\quad \sup_{n\geq0}\norm{w^n}_V\leq R_0 .
\]
The same result holds even if the convective term is omitted.
\end{theorem}
\begin{proof}
We first choose the bounds and only afterwards restrict $\tau$. The constants in the first line below will be used to estimate the stages in $H$ and their averages in $V$. Those in the second line will give a starting value and a bound for the Gr\"onwall inequality. Put
\begin{equation}\label{eq:constants0}
\begin{aligned}
 E_0&=\max\left\{X_0+b_0,\frac{2(b_0+2)}{\nu\lambda_1}\right\},
 &\bar z&=\frac{E_0+2(b_0+1)}{\nu},\\
 M&=\max\left\{\norm{u^0}_V,\,2\sqrt{\bar z}+\tfrac12\norm{u^0}_V+4\right\},
 &\gamma&=K_\nu E_0(2\bar z+5).
\end{aligned}
\end{equation}
Finally, let $p=\e^{2\gamma}(1+M^2+4b_1)$ and $R_0=1+\sqrt p$. In particular $R_0\geq4$. With $\xi=\xi(\tau,R_0)$ and $\eta=\eta(\tau,R_0)$ as in \eqref{eq:xi} and \eqref{eq:e-small}, choose $\tau_0\in(0,1]$ so that for $0<\tau\leq\tau_0$
\begin{equation}\label{eq:steps0}
\begin{aligned}
 &\xi\leq1,\quad \tau C_L^2R_0^2\leq\nu,\quad
 C_L\eta R_0^2\leq1,\quad \nu\lambda_1\eta^2\leq4,\quad \tau R_0^2\leq1,\\
 &\sqrt2\,C_\Omega(\nu\tau)^{1/4} E_0^{1/4}R_0^{1/2}\leq\nu/4,\quad
 D\tau^{1/4}\nu^{-3/4}(\lambda_1^{-1/4}F+C_BR_0^2)\leq1 .
\end{aligned}
\end{equation}
This is possible since all the left-hand sides tend to zero independently of $\theta$.

We proceed by induction. Clearly $\Pi_0\leq\norm{u^0}_V^2\leq p$. Suppose that we have constructed $u^0,\ldots,u^{l-1}$ with $\Pi_j\leq p$ up to $j=l-1$. Since $\sqrt{\Pi_{l-1}}\leq R_0-1$, Lemma~\ref{lem:stage-energy} gives a unique stage $w^{l-1}$ and we put $u^l=(w^{l-1}-(1-\theta)u^{l-1})/\theta$. In particular, at every step $0\leq j<l$ we have
\begin{equation}\label{eq:consequences0}
 \norm{w^j}_V\leq R_0,\quad Z_j\leq(\sqrt{\Pi_j}+1)^2\leq2(\Pi_j+1).
\end{equation}
It remains to show that $\Pi_l\leq p$. We shall use only the stages already constructed.

\emph{1. The stages in $H$.} By convexity and \eqref{eq:Henergy},
$\norm{w^0}^2\leq(1-\theta)X_0+\theta X_1\leq X_0+\theta\tau b_0\leq E_0$.
For $1\leq k<l$, Lemma~\ref{lem:stage-L2} gives $\norm{e^k}\leq\eta$, while $\norm{e^k}_V\leq2R_0$. Thus, by \eqref{eq:lady},
\[
 \abs{b(e^k,w^k,e^k)}\leq C_L\norm{e^k}\norm{e^k}_V\norm{w^k}_V
 \leq2 C_L\eta R_0^2\leq2 .
\]
Since $2\theta(1-\theta)\leq1/2$ and $2\abs{\ip{\bar f_k}{m^k}}\leq\nu\norm{m^k}_V^2+b_0$, dropping the nonnegative term with $\delta$ in \eqref{eq:stage-L2} we obtain
\begin{equation}\label{eq:stage-L2-ineq}
 \norm{w^k}^2-\norm{w^{k-1}}^2+\nu\tau\norm{m^k}_V^2\leq\tau(b_0+1).
\end{equation}
Now $w^k=m^k+(1-\theta)e^k$, so $\norm{w^k}^2\leq2\norm{m^k}^2+\eta^2/2$. Consequently
\[
 \nu\norm{m^k}_V^2\geq \tfrac12\nu\lambda_1\norm{w^k}^2-\tfrac14\nu\lambda_1\eta^2
 \geq \tfrac12\nu\lambda_1\norm{w^k}^2-1 .
\]
It follows that $(1+\nu\lambda_1\tau/2)\norm{w^k}^2\leq\norm{w^{k-1}}^2+\tau(b_0+2)$. The choice of $E_0$ gives $\norm{w^k}^2\leq E_0$ for all $k<l$. Summing \eqref{eq:stage-L2-ineq} from $i+1$ to $j$ yields
\begin{equation}\label{eq:window0}
 \tau\sum_{k=i+1}^{j}\norm{m^k}_V^2
 \leq\frac{E_0+(j-i)\tau(b_0+1)}{\nu}\leq\bar z
 \quad\text{if }0\leq i\leq j<l,\quad (j-i)\tau\leq2 .
\end{equation}

\emph{2. The recurrence for $\Pi_n$.} We can now verify \eqref{eq:smallness} by \eqref{eq:steps0}. Using \eqref{eq:consequences0} in Lemma~\ref{lem:Pi-energy} and setting $a_n=K_\nu E_0\norm{Sw^n}_V^2$ we obtain
\begin{equation}\label{eq:Pi-rec0}
 \Pi_{n+1}+1\leq(1+2\tau a_n)(\Pi_n+1)+2\tau b_1,\quad 0\leq n<l .
\end{equation}
To estimate the sum of the coefficients $a_n$ we use \eqref{eq:e-small} in the form
$\norm{Sw^n}_V\leq\norm{m^{n+1}}_V+1$. Notice that this is possible only for $n\leq l-2$. At the last index we have instead $\tau\norm{Sw^{l-1}}_V^2\leq\tau R_0^2\leq1$. Thus for $0\leq i<l$ and $(l-i)\tau\leq2$,
\[
 \tau\sum_{n=i}^{l-1}a_n\leq K_\nu E_0\left(2\tau\sum_{k=i+1}^{l-1}\norm{m^k}_V^2+2(l-i)\tau+1\right)
 \leq\gamma .
\]
In iterating \eqref{eq:Pi-rec0} each summand is multiplied by at most
$\prod_{n=i}^{l-1}(1+2\tau a_n)\leq\exp(2\tau\sum_{n=i}^{l-1}a_n)$. Hence
\begin{equation}\label{eq:gronwall0}
 \Pi_l+1\leq\e^{2\gamma}\left(\Pi_i+1+2(l-i)\tau b_1\right)
 \leq\e^{2\gamma}\left(\Pi_i+1+4b_1\right).
\end{equation}

\emph{3. Where should we start the iteration?} We have to find an $i$ with $(l-i)\tau\leq2$ and $\sqrt{\Pi_i}\leq M$. If $l\tau\leq2$ we simply take $i=0$. Otherwise, let $N=\lceil1/\tau\rceil$. Since $\tau R_0^2\leq1$ and $R_0\geq4$, we have $1\leq N\tau$ and $(N+1)\tau\leq1+2\tau\leq3/2$. By \eqref{eq:window0},
\[
 \min_{l-N\leq k\leq l-1}\norm{m^k}_V^2
 \leq\frac{\tau}{N\tau}\sum_{k=l-N}^{l-1}\norm{m^k}_V^2\leq\bar z .
\]
Choose a minimizing $k$ and put $i=k-1$. Then $(l-i)\tau\leq(N+1)\tau$ and \eqref{eq:e-small} give $\norm{Sw^i}_V\leq\sqrt{\bar z}+1$. At this point, we use Lemma~\ref{lem:stiff}. Since $\max_{j\leq i}Z_j\leq R_0^2$, the last condition of \eqref{eq:steps0} and \eqref{eq:equiv} give
\[
 \sqrt{\Pi_i}\leq\norm{w^i}_V+1
 \leq 2(\sqrt{\bar z}+1)+\tfrac12\norm{u^0}_V+2\leq M .
\]
In either case \eqref{eq:gronwall0} gives $\Pi_l+1\leq p$. This completes the induction. Uniqueness at each step implies uniqueness of the whole trajectory. All estimates remain valid for $B=0$.
\end{proof}
\begin{remark}\label{rem:midpoint-stage}
For $l\tau>2$ the stage bound can be made independent of $\norm{u^0}_V$ if $\norm{u^0}$ is fixed. Indeed, the index $i$ in the last part of the proof satisfies $i\tau>1/2$. On the higher modes in \eqref{eq:theta-rep},
\[
 \frac{\sqrt\lambda}{y}|R_\theta(\nu\tau\lambda)|^i
 \leq(\theta\nu\tau)^{-1/2}y^{-1/2}\e^{-i/y}
 \leq(2\e i\theta\nu\tau)^{-1/2}\leq\sqrt{2/(\e\nu)} .
\]
Thus we can replace $\norm{u^0}_V/2$ in the estimate of $\sqrt{\Pi_i}$ by $\sqrt{2/(\e\nu)}\norm{u^0}$. Now apply \eqref{eq:gronwall0} and $\norm{w^l}_V\leq\sqrt{\Pi_l}+1$. The step restriction still depends on $\norm{u^0}_V$.
\end{remark}

\subsection{From the stages to the values at the time nodes}\label{sec:recover}
We now use the same stage estimate to answer two questions. How small can the perturbation $\theta-1/2$ be if we want a uniform bound for $u^n$? If we keep $\theta=1/2$, how large a time step can we take after discretizing in space?

The following simple observation will be useful in both cases. It suffices to estimate $\norm{u^{n+1}}_V$ at those steps at which $Y_{n+1}>Y_n$. Indeed, if this norm is at most $M_1$ at every such step, then at all steps it is at most $\max\{\norm{u^0}_V,M_1\}$, by induction. On the other hand, by \eqref{eq:Venergy} and Theorem~\ref{thm:midpoint-stage},
\begin{equation}\label{eq:rise}
 Y_{n+1}>Y_n\quad\Longrightarrow\quad
 \frac{2\delta}{\tau}\norm{d^n}_V^2+\nu\norm{Aw^n}^2\leq L,
 \quad L=b_1+K_\nu E_0R_0^4 .
\end{equation}
The first term will be used for the perturbed method and the second one for the Galerkin approximation.

\begin{theorem}[Dependence on the perturbation]\label{thm:everyc}
Under the assumptions of Theorem~\ref{thm:midpoint-stage}, let $0<\tau\leq\tau_0$ and $0<\delta=\theta-1/2\leq1/2$. Then
\begin{equation}\label{eq:shift-bound}
 \sup_{n\geq0}\norm{u^n}_V
 \leq\max\left\{\norm{u^0}_V,\ R_0+(1-\theta)\sqrt{\frac{\tau L}{2\delta}}\right\}.
\end{equation}
In particular, for $\delta=c\tau$, $c>0$, the second entry in the maximum is at most $R_0+\sqrt{L/(8c)}$. The power $c^{-1/2}$ as $c\downarrow0$ is optimal on the disk for the class of forces bounded by $F>0$.
\end{theorem}
\begin{proof}
Since $u^{n+1}=w^n+(1-\theta)d^n$, at each step with $Y_{n+1}>Y_n$ we have by \eqref{eq:rise}
\[
 \norm{u^{n+1}}_V\leq\norm{w^n}_V+(1-\theta)\norm{d^n}_V
 \leq R_0+(1-\theta)\sqrt{\frac{\tau L}{2\delta}} .
\]
This gives \eqref{eq:shift-bound} by the observation preceding the theorem. For $\delta=c\tau$ we use $1-\theta\leq1/2$.

To see whether the estimate can be improved, let us start from rest on the disk and choose $f_n=(-1)^nF\phi_j$ as in Theorem~\ref{thm:sharp}. The operators $S$ and $\mathcal R=I-\nu\tau AS$ preserve the span of $\phi_j$. The linear stages are therefore azimuthal and $B(w^n,w^n)=0$. By uniqueness in Theorem~\ref{thm:midpoint-stage} this is the nonlinear trajectory. The calculation of the two-cycle gives
\begin{equation}\label{eq:shift-lower}
 \lim_{n\to\infty}\norm{u^n}_V
 =\frac{F\tau\sqrt{\lambda_j}}{2(1+\delta\nu\tau\lambda_j)}
 =\frac{F}{4\sqrt\nu}\sqrt{\frac{\tau}{\delta}}\,
      \frac{2\sqrt{x_j}}{1+x_j},\quad x_j=\delta\nu\tau\lambda_j .
\end{equation}
For each fixed $c>0$ take $\delta=c\tau$ and choose $j=j(\tau)$ so that $x_j\to1$ as $\tau\downarrow0$. This is possible by \eqref{eq:bessel}, since the target eigenvalue $1/(c\nu\tau^2)$ tends to infinity and consecutive azimuthal eigenvalues have ratio tending to one. Hence any bound uniform over sufficiently small steps and all these forces is at least $F/(4\sqrt{c\nu})$. This proves optimality. Notice that the force is allowed to vary with $c$ and $\tau$ here.
\end{proof}
The same calculation with $\delta=c\tau^\alpha$ gives $x_j\to1$ on choosing $\lambda_j\sim(c\nu\tau^{1+\alpha})^{-1}$. Thus for $\alpha>1$ the right-hand side of \eqref{eq:shift-lower} diverges like $\tau^{(1-\alpha)/2}$, whereas for $0<\alpha\leq1$ the upper estimate \eqref{eq:shift-bound} is uniform for small $\tau$. Consequently, the distinction between the two ranges of exponents persists in the nonlinear problem.

\begin{theorem}[Spectral Galerkin approximation at the midpoint]\label{thm:gal-upper}
Let $H_\Lambda$ be the span of all Stokes eigenfunctions with eigenvalues at most $\Lambda$ and $P_\Lambda$ the orthogonal projection onto $H_\Lambda$. On a bounded smooth planar domain consider \eqref{eq:galerkin} with $u^0=P_\Lambda u_0$, $u_0\in V$ and $\sup_n\norm{f_n}\leq F$. There exist $\tau_0,R_0,C>0$, independent of $\Lambda$, such that for $0<\tau\leq\tau_0$ the solution is unique and
\begin{equation}\label{eq:gal-bound}
 \sup_n\norm{w^n}_V\leq R_0,\quad
 \sup_n\norm{u^n}_V\leq\max\left\{\norm{u_0}_V,\ R_0+C\tau\sqrt\Lambda\right\}.
\end{equation}
On the unit disk, for $F>0$ and $u_0=0$, a bound uniform in $\Lambda$, $n$ and all such forces along a family $0<\tau(\Lambda)\leq\tau_0$ holds for the endpoints if and only if $\sup_\Lambda\tau(\Lambda)\sqrt\Lambda<\infty$.
\end{theorem}
\begin{proof}
Let us first check that the constants in the stage estimate can be chosen independently of $\Lambda$. In the eigenbasis of $A$ the projection simply omits the terms with $\lambda_j>\Lambda$. Hence it commutes with $S$ and $\mathcal R$, and
\[
 \norm{A^sP_\Lambda v}^2=\sum_{\lambda_j\leq\Lambda}\lambda_j^{2s}|v_j|^2
 \leq\norm{A^sv}^2
\]
whenever the right-hand side is finite. In particular, this holds for $s=-1/4$, so \eqref{eq:SB} applies to $P_\Lambda B$ with the same constant. The contraction in Lemma~\ref{lem:stage-energy} now acts on the ball in $H_\Lambda$. All test functions used in the energy estimates belong to $H_\Lambda$, so $\ip{P_\Lambda B(v,w)}{\phi}=b(v,w,\phi)$ in these tests. The multiplier estimates in Lemma~\ref{lem:stiff} hold for any subset of the spectrum. Thus, Theorem~\ref{thm:midpoint-stage} applies with the initial norms bounded by those of $u_0$, giving the first estimate in \eqref{eq:gal-bound} and the uniqueness.

For the second estimate, take a step with $Y_{n+1}>Y_n$. By \eqref{eq:rise} we have $\norm{Aw^n}\leq T:=(L/\nu)^{1/2}$. Taking the supremum in \eqref{eq:tri} over unit vectors $\phi\in H_\Lambda$ gives
\[
 \norm{P_\Lambda B(w^n,w^n)}\leq C_\Omega E_0^{1/4}R_0 T^{1/2}.
\]
It follows from \eqref{eq:galerkin} that $\norm{d^n}\leq\tau(F+\nu T+C_\Omega E_0^{1/4}R_0T^{1/2})=:2C\tau$. This is where the spatial discretization enters the argument. Since $d^n\in H_\Lambda$,
\[
 \norm{d^n}_V^2=\sum_{\lambda_j\leq\Lambda}\lambda_j|d_j^n|^2
 \leq\Lambda\norm{d^n}^2,\quad
 \norm{u^{n+1}}_V\leq\norm{w^n}_V+\tfrac12\norm{d^n}_V
 \leq R_0+C\tau\sqrt\Lambda .
\]
This proves \eqref{eq:gal-bound}. Conversely, if $\tau(\Lambda)\sqrt\Lambda$ is unbounded, it tends to infinity along a subsequence with $\Lambda\to\infty$. On the disk, the single mode in the proof of Corollary~\ref{cor:galerkin} gives a limiting norm $F\tau(\Lambda)\alpha_J/2$ with $\alpha_J/\sqrt\Lambda\to1$. The construction works for every $\tau>0$. The step restriction in that corollary was used only for uniqueness, which follows here from the first part of the proof. Thus, the limiting norms are unbounded along this subsequence.
\end{proof}

\subsection{Second-order convergence on finite intervals}\label{sec:accuracy}
The long-time bound requires only bounded force samples and an initial value in $V$. We now assume a smooth exact solution and examine the error on a fixed time interval.
\begin{theorem}[Second-order convergence]\label{thm:accuracy}
Let $c>0$ and suppose that the projected Navier-Stokes equations hold pointwise on $[0,T]$ with $u\in C^3([0,T];\D(A))$. Put $\theta=1/2+c\tau$, $u^0=u(0)$ and $f_n=f(t_n+\theta\tau)$ whenever $t_{n+1}\leq T$. Then, for sufficiently small $\tau$,
\[
\max_{0\leq n\tau\leq T}\norm{u^n-u(t_n)}_V\leq C_T\tau^2 ,
\]
where $C_T$ may depend on $T$, the regularity of the exact solution and the fixed data, but not on $\tau$.
\end{theorem}
\begin{proof}
Put $U^n=u(t_n)$, $W^n=\theta U^{n+1}+(1-\theta)U^n$, $e^n=u^n-U^n$ and $h=w^n-W^n=\theta e^{n+1}+(1-\theta)e^n$. Expanding about $s_n=t_n+\theta\tau$ gives
\begin{align*}
 W^n-u(s_n)&=\tfrac12\theta(1-\theta)\tau^2u_{tt}(s_n)+O(\tau^3),\\
 \frac{U^{n+1}-U^n}{\tau}-u_t(s_n)&=(\tfrac12-\theta)\tau u_{tt}(s_n)+O(\tau^2).
\end{align*}
The first expansion holds in $\D(A)$ and the second in $H$. Since $\tfrac12-\theta=-c\tau$, both differences are $O(\tau^2)$. By continuity of $A:\D(A)\to H$ and $B:\D(A)\times\D(A)\to H$ the residual
\[
\rho_n=\frac{U^{n+1}-U^n}{\tau}+\nu AW^n+B(W^n,W^n)-f_n
\]
satisfies $\norm{\rho_n}\leq C_T\tau^2$. Subtracting the two equations we obtain
\[
 \frac{e^{n+1}-e^n}{\tau}+\nu Ah+B(w^n,h)+B(h,W^n)=-\rho_n .
\]
Theorem~\ref{thm:midpoint-stage} gives a uniform bound for $\norm{w^n}_V$ (we may extend the samples by zero past the last step). Thus, by \eqref{eq:tri}, \eqref{eq:poincare} and Young's inequality,
\begin{align*}
 2\abs{b(w^n,h,Ah)+b(h,W^n,Ah)}
 &\leq C_T\left(\norm{h}_V^{1/2}\norm{Ah}^{3/2}+\norm{h}_V\norm{Ah}\right)\\
 &\leq\tfrac\nu2\norm{Ah}^2+C_T\norm{h}_V^2 .
\end{align*}
We test the error equation with $2\tau Ah$ and use \eqref{eq:identity} together with $2\abs{\ip{\rho_n}{Ah}}\leq\nu\norm{Ah}^2+\nu^{-1}\norm{\rho_n}^2$. By convexity of the squared norm we arrive at
\[
\norm{e^{n+1}}_V^2-\norm{e^n}_V^2\leq C_T\tau\left(\norm{e^{n+1}}_V^2+\norm{e^n}_V^2\right)+C_T\tau^5 .
\]
For $C_T\tau\leq1/2$ we can move the term containing $\norm{e^{n+1}}_V^2$ to the left-hand side and divide by $1-C_T\tau$. The discrete Gr\"onwall inequality and $e^0=0$ give $\max_{n\tau\leq T}\norm{e^n}_V^2\leq C_T'\tau^4$, which concludes the proof.
\end{proof}
\begin{remark}
The assumption $u\in C^3([0,T];\D(A))$ up to $t=0$ entails compatibility conditions on $u_0$ and $f$ at the initial time. For less regular data, the preceding argument does not give the same order near $t=0$. In this case, one possibility is to use a damped start, as in \cite{R84}.
\end{remark}

\section{Numerical illustrations}\label{sec:numerics}
We numerically illustrate the two growth rates obtained in Section~\ref{sec:endpoints}. In both examples, we take $\nu=1$, $u^0=0$ and the unit disk as the spatial domain. Since the projection of the nonlinear term vanishes, all the calculations can be carried out in the basis \eqref{eq:bessel}.

First, we would like to see how close a single azimuthal mode is to realizing the supremum in \eqref{eq:Gn}. For $\tau=0.1$ the first eigenvalue satisfies $\nu\tau\alpha_1^2<2$. Thus, we allow a constant force for modes with $R(z_j)\geq0$ and an alternating one otherwise. Summing the geometric progression in \eqref{eq:ext-modal} we obtain the lower bound
\[
 \mathcal G_n\geq\max_{j\geq1}
 \max\left\{\frac{1}{\nu\alpha_j},\frac{\tau\alpha_j}{2}\right\}
 (1-|R(z_j)|^n),\quad z_j=\nu\tau\alpha_j^2 .
\]
In each row of Table~\ref{tab:worst} the maximum occurs for $R(z_j)<0$. To verify the truncation in this maximization, we used the bound $2n/(\nu\alpha_j)$ for the contribution of any omitted mode. Already for $n=5$ the difference between the normalized lower bound and \eqref{eq:envelope} is less than $0.0017$. Notice also that the maximizing index increases as $\sqrt n$, in agreement with Theorem~\ref{thm:ext-sharp}.
\begin{table}[!ht]
\centering
\caption{Bounds for $\mathcal G_n/\sqrt{t_n/\nu}$ on the disk at $\nu=1$ and $\tau=0.1$. The lower bound uses mode $j$. The upper bounds are \eqref{eq:envelope} and \eqref{eq:ext-upper}, respectively. Entries are rounded to the nearest six decimals.}\label{tab:worst}
\begin{tabular}{rrrrr}
\toprule
$n$ & $j$ & Single mode & Scalar envelope & Explicit upper bound\\
\midrule
5 & 4 & 0.638224 & 0.639871 & 0.640214\\
10 & 5 & 0.635532 & 0.638594 & 0.638684\\
100 & 18 & 0.638055 & 0.638177 & 0.638178\\
1\,000 & 57 & 0.638142 & 0.638173 & 0.638173\\
10\,000 & 179 & 0.638171 & 0.638173 & 0.638173\\
100\,000 & 568 & 0.638173 & 0.638173 & 0.638173\\
1\,000\,000 & 1\,796 & 0.638173 & 0.638173 & 0.638173\\
\bottomrule
\end{tabular}
\end{table}

\begin{figure}[!ht]
\centering
\includegraphics[width=1.00\linewidth]{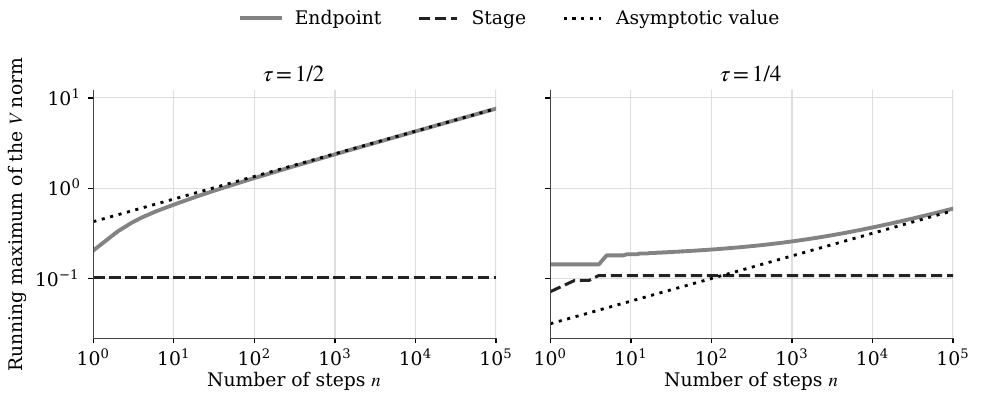}
\caption{Running maxima of $\norm{u^m}_V$ ($1\leq m\leq n$) and $\norm{w^m}_V$ ($0\leq m<n$) for the fixed forcing on the disk, with $\nu=1$, $u^0=0$ and $20\,000$ modes. Dotted curves give the resonant asymptotic $2^{-k^2}C_*\tau^{3/4}n^{1/4}$ for $\tau=2^{-k}$.}\label{fig:growth}
\end{figure}

In the second example, the force is fixed and is given by Theorem~\ref{thm:B}. We use \eqref{eq:samples} to evaluate it at the midpoints and retain $20\,000$ azimuthal modes. Figure~\ref{fig:growth} shows the largest value of each of the two norms up to the $n$th step. For $\tau=1/2$ only the first harmonic contributes, and we can see the predicted rate quite early. For $\tau=1/4$ it is the second harmonic that produces growth. Its coefficient is eight times smaller, and we have to wait considerably longer for its contribution to dominate that of the first harmonic.

\begin{samepage}
The largest stage norms up to $n=10^5$ were $0.10283$ and $0.10866$ for $\tau=1/2$ and $\tau=1/4$, respectively. On increasing the number of modes to $40\,000$, the relative changes in $\norm{u^{10^5}}_V$, measured with respect to the finer solution, were $4.1\times10^{-7}$ and $1.1\times10^{-6}$, respectively. For any fixed truncation Theorem~\ref{thm:C} gives a bound for all $n$, since these trajectories are azimuthal.
\par\end{samepage}

\section{Conclusions and further questions}\label{sec:conclusion}
We have seen that the answer to \eqref{eq:question} depends on which of the two approximations furnished by the implicit midpoint method we consider. For the arithmetic means of consecutive velocities, the answer is affirmative for arbitrary data and sufficiently small time steps. For the values at the time nodes even a smooth force of period may give an unbounded gradient. The example uses a force with a nonvanishing tangential component on the boundary. It would be interesting to determine to what extent the rate of growth depends on this trace and on the geometry of the domain.

We used the estimate of the stages in two ways. For $\theta=1/2+c\tau$ the difference of consecutive velocities is controlled by numerical dissipation. For the midpoint method discretized in space we used the inverse inequality in the spectral subspace. In both cases, it suffices to estimate this difference when $\norm{u^{n+1}}_V>\norm{u^n}_V$. The resulting bounds have the optimal dependence on $c$ and on $\tau\sqrt\Lambda$ on the disk. It would be interesting to investigate whether the sufficient condition for the spectral Galerkin scheme carries over to finite elements, where the projection and the Stokes resolvent need not commute.

\begin{samepage}
Finally, the time dependence of the force is essential in our construction. For the Stokes problem a constant force can be eliminated by subtracting the stationary solution. Does \eqref{eq:question} hold for the nonlinear midpoint method with a time-independent force? Another question concerns the effect of varying the time step on the accumulation of alternating samples.
\par\end{samepage}
\section*{Declarations}
\noindent\textit{Use of generative AI.}
The OpenAI Codex model assisted with proof refinement and checking, literature search, numerical verification, and overall language-wise manuscript preparation. Specifically, it helped to strengthen the author's initial argument in Theorem E allowing for the full $c>0$ range. In addition, it assisted with the spectral estimates, the derivation and checking of the uniform stage, and Galerkin bounds. The author appreciates the access provided by OpenAI through its ChatGPT for Academic Researchers program. The author reviewed and edited the resulting material and take full responsibility for the content of this work.


\begin{thebibliography}{99}
\bibitem{Aggul} Mustafa Aggul. Stabilized second-order $\theta$-methods: preserving accuracy and enforcing imaginary-axis damping via $\theta=\frac12+\kappa h$. \emph{Evolution Equations and Control Theory}, 23:295-307, 2026. \refdoi{10.3934/eect.2026064}.

\bibitem{BSPT} Isabel Barrio Sanchez, Wenlong Pei, and Catalin Trenchea. Long-time $L^2$ \& $H^1$-stability of the family of DLN methods for the two-dimensional incompressible Navier-Stokes equations. Preprint, \href{https://arxiv.org/abs/2605.04455}{arXiv:2605.04455}, 2026.

\bibitem{BSTP} Isabel Barrio Sanchez, Catalin Trenchea, and Wenlong Pei. Long-time $H^1$-stability of the Cauchy one-leg $\theta$-method for the Navier-Stokes equations. \emph{Numerical Methods for Partial Differential Equations}, 42(5):e70137, 2026. \refdoi{10.1002/num.70137}.

\bibitem{BS19} Sean Breckling and Sidney Shields. The long-time $L^2$ and $H^1$ stability of linearly extrapolated second-order time-stepping schemes for the 2D incompressible Navier-Stokes equations. \emph{Applied Mathematics and Computation}, 342:263-279, 2019. \refdoi{10.1016/j.amc.2018.09.022}.

\bibitem{BT20} John Burkardt and Catalin Trenchea. Refactorization of the midpoint rule. \emph{Applied Mathematics Letters}, 107:106438, 2020. \refdoi{10.1016/j.aml.2020.106438}.

\bibitem{CW16} Kelong Cheng and Cheng Wang. Long time stability of high order multistep numerical schemes for two-dimensional incompressible Navier-Stokes equations. \emph{SIAM Journal on Numerical Analysis}, 54(5):3123-3144, 2016. \refdoi{10.1137/16M1061588}.

\bibitem{Dah76} Germund Dahlquist. Error analysis for a class of methods for stiff non-linear initial value problems. In \emph{Numerical Analysis (Dundee 1975)}, volume~506 of Lecture Notes in Mathematics, pages 60-72. Springer, Berlin, 1976. \refdoi{10.1007/BFb0080115}.

\bibitem{FW18} Lukas Failer and Thomas Wick. Adaptive time-step control for nonlinear fluid-structure interaction. \emph{Journal of Computational Physics}, 366:448-477, 2018. \refdoi{10.1016/j.jcp.2018.04.021}.

\bibitem{FM} Hiroshi Fujita and Hiroko Morimoto. On fractional powers of the Stokes operator. \emph{Proceedings of the Japan Academy}, 46(10):1141-1143, 1970. \refdoi{10.2183/pjab1945.46.1141}.

\bibitem{GTWWW12} Sigal Gottlieb, Florentina Tone, Cheng Wang, Xiaoming Wang, and Djoko Wirosoetisno. Long time stability of a classical efficient scheme for two-dimensional Navier-Stokes equations. \emph{SIAM Journal on Numerical Analysis}, 50(1):126-150, 2012. \refdoi{10.1137/110834901}.

\bibitem{HW2} Ernst Hairer and Gerhard Wanner. \emph{Solving Ordinary Differential Equations II. Stiff and Differential-Algebraic Problems}, volume~14 of Springer Series in Computational Mathematics. Springer, Berlin, second edition, 1996. \refdoi{10.1007/978-3-642-05221-7}.

\bibitem{HR86} John G. Heywood and Rolf Rannacher. Finite element approximation of the nonstationary Navier-Stokes problem. Part II: Stability of solutions and error estimates uniform in time. \emph{SIAM Journal on Numerical Analysis}, 23(4):750-777, 1986. \refdoi{10.1137/0723049}.

\bibitem{HR90} John G. Heywood and Rolf Rannacher. Finite-element approximation of the nonstationary Navier-Stokes problem. Part IV: Error analysis for second-order time discretization. \emph{SIAM Journal on Numerical Analysis}, 27(2):353-384, 1990. \refdoi{10.1137/0727022}.

\bibitem{HSW26} Fukeng Huang, Jie Shen, and Xiaoming Wang. High-order long-time stable methods for the forced incompressible Navier-Stokes equations. Preprint, \href{https://arxiv.org/abs/2611.10436}{arXiv:2611.10436}, 2026.

\bibitem{Ilyin} Alexei A. Ilyin. On the spectrum of the Stokes operator. \emph{Functional Analysis and Its Applications}, 43(4):254-263, 2009. \refdoi{10.1007/s10688-009-0034-x}.

\bibitem{KLL16} Bal\'azs Kov\'acs, Buyang Li, and Christian Lubich. A-stable time discretizations preserve maximal parabolic regularity. \emph{SIAM Journal on Numerical Analysis}, 54(6):3600-3624, 2016. \refdoi{10.1137/15M1040918}.

\bibitem{LWWW26} Hong-lin Liao, Xiaoming Wang, Xuping Wang, and Cao Wen. Long-time stability of implicit-explicit Runge-Kutta methods for two-dimensional incompressible flows. Preprint, \href{https://arxiv.org/abs/2605.05645}{arXiv:2605.05645}, 2026.

\bibitem{Lin71} Bengt Lindberg. On smoothing and extrapolation for the trapezoidal rule. \emph{BIT Numerical Mathematics}, 11(1):29-52, 1971. \refdoi{10.1007/BF01935326}.

\bibitem{LR82} Mitchell Luskin and Rolf Rannacher. On the smoothing property of the Crank-Nicolson scheme. \emph{Applicable Analysis}, 14(2):117-135, 1982. \refdoi{10.1080/00036818208839415}.

\bibitem{Metivier} Guy M\'etivier. Valeurs propres d'op\'erateurs d\'efinis par la restriction de syst\`emes variationnels \`a des sous-espaces. \emph{Journal de Math\'ematiques Pures et Appliqu\'ees}, 57:133-156, 1978.

\bibitem{DLMF} NIST Digital Library of Mathematical Functions. Chapter~10: Bessel functions, in particular Sections~10.6, 10.21 and 10.22. \url{https://dlmf.nist.gov/10}.

\bibitem{Os03} Ole {\O}sterby. Five ways of reducing the Crank-Nicolson oscillations. \emph{BIT Numerical Mathematics}, 43(4):811-822, 2003. \refdoi{10.1023/B:BITN.0000009942.00540.94}.

\bibitem{R84} Rolf Rannacher. Finite element solution of diffusion problems with irregular data. \emph{Numerische Mathematik}, 43(2):309-327, 1984. \refdoi{10.1007/BF01390130}.

\bibitem{R88} Rolf Rannacher. Stability and smoothing properties of time discretization schemes. In S.~N. Atluri and G.~Yagawa, editors, \emph{Computational Mechanics '88}, pages 1687-1690. Springer, Berlin, 1988. \href{https://doi.org/10.1007/978-3-642-61381-4_445}{doi:\,10.1007/978-3-642-61381-4\_445}.

\bibitem{RT23} Leo G. Rebholz and Florentina Tone. Long-time $H^1$-stability of BDF2 time stepping for 2D Navier-Stokes equations. \emph{Applied Mathematics Letters}, 141:108624, 2023. \refdoi{10.1016/j.aml.2023.108624}.

\bibitem{RW15} Thomas Richter and Thomas Wick. On time discretizations of fluid-structure interactions. In T.~Carraro, M.~Geiger, S.~K\"orkel, and R.~Rannacher, editors, \emph{Multiple Shooting and Time Domain Decomposition Methods}, volume~9 of Contributions in Mathematical and Computational Sciences, pages 377-400. Springer, Cham, 2015. \href{https://doi.org/10.1007/978-3-319-23321-5_15}{doi:\,10.1007/978-3-319-23321-5\_15}.

\bibitem{Temam} Roger Temam. \emph{Navier-Stokes Equations: Theory and Numerical Analysis}. AMS Chelsea Publishing, Providence, RI, 2001.

\bibitem{Tone07} Florentina Tone. On the long-time stability of the Crank-Nicolson scheme for the 2D Navier-Stokes equations. \emph{Numerical Methods for Partial Differential Equations}, 23(5):1235-1248, 2007. \refdoi{10.1002/num.20219}.

\bibitem{TW06} Florentina Tone and Djoko Wirosoetisno. On the long-time stability of the implicit Euler scheme for the two-dimensional Navier-Stokes equations. \emph{SIAM Journal on Numerical Analysis}, 44(1):29-40, 2006. \refdoi{10.1137/040618527}.

\end{thebibliography}
\end{document}